\documentclass[10pt,reqno]{amsart}
\usepackage[T1]{fontenc}
\usepackage{lmodern}
\usepackage{amsmath,amssymb,amsthm,booktabs,array}
\usepackage{enumitem}
\usepackage{xcolor}
\IfFileExists{stmaryrd.sty}{\usepackage{stmaryrd}}{%
  \newcommand{\llbracket}{\mathopen{[\mkern-3mu[}}%
  \newcommand{\rrbracket}{\mathclose{]\mkern-3mu]}}%
}
\usepackage[a4paper,left=0.85in,right=0.85in,top=0.75in,bottom=0.75in]{geometry}
\usepackage{tikz}
\usepackage{flafter}
\usetikzlibrary{arrows.meta,calc,patterns}
\definecolor{eqrefred}{RGB}{255,0,0}
\definecolor{refblue}{RGB}{0,0,255}
\definecolor{leafblue}{RGB}{34,94,168}
\definecolor{leafgreen}{RGB}{35,124,94}
\usepackage[colorlinks=true,linkcolor=eqrefred,citecolor=refblue,urlcolor=refblue,linktoc=all]{hyperref}
\let\originaleqref\eqref
\renewcommand{\eqref}[1]{\textcolor{eqrefred}{\originaleqref{#1}}}
\allowdisplaybreaks[2]
\numberwithin{equation}{section}
\newtheorem{theorem}{Theorem}[section]
\newtheorem{lemma}[theorem]{Lemma}
\newtheorem{proposition}[theorem]{Proposition}

\theoremstyle{definition}
\newtheorem{definition}[theorem]{Definition}
\theoremstyle{remark}
\newtheorem{remark}[theorem]{Remark}
\newcommand{\R}{\mathbb R}
\newcommand{\dd}{\,\mathrm d}
\usepackage{microtype}
\usepackage{etoolbox}
\makeatletter
\apptocmd{\normalsize}{%
  \setlength{\abovedisplayskip}{4pt plus 1pt minus 1pt}%
  \setlength{\belowdisplayskip}{4pt plus 1pt minus 1pt}%
  \setlength{\abovedisplayshortskip}{1pt plus 1pt}%
  \setlength{\belowdisplayshortskip}{2pt plus 1pt minus 1pt}%
  \setlength{\jot}{2pt}%
}{}{}
\patchcmd{\@maketitle}{\global\topskip42\p@}{\global\topskip24\p@}{}{}
\patchcmd{\@maketitle}{\dimen@34\p@}{\dimen@20\p@}{}{}
\patchcmd{\@setauthors}{\@topsep30\p@}{\@topsep20\p@}{}{}
\patchcmd{\@setabstracta}{\skip@20\p@}{\skip@14\p@}{}{}
\makeatother
\setlist{nosep}
\newif\ifshowreview
\showreviewtrue

\title[Entire anisotropic minimal graphs over Lawson cones]
{\small Entire anisotropic minimal graphs over Lawson cones}
\author{Zhenye Qian}
\address{Department of Mathematics, The Chinese University of Hong Kong,
Shatin, New Territories, Hong Kong}
\email{zyqian@math.cuhk.edu.hk}

\author{Song Wang}
\address{Department of Mathematics, The Chinese University of Hong Kong,
Shatin, New Territories, Hong Kong}
\email{songw@link.cuhk.edu.hk}

\author{Juncheng Wei}
\address{Department of Mathematics, The Chinese University of Hong Kong,
Shatin, New Territories, Hong Kong}
\email{wei@math.cuhk.edu.hk}

\hypersetup{pdfauthor={Zhenye Qian, Song Wang, Juncheng Wei}}
\date{}
\hypersetup{bookmarksdepth=2,pdftitle={Entire anisotropic minimal graphs over Lawson cones}}

\begin{document}

\begin{abstract}
In this paper, we construct entire anisotropic minimal graphs
asymptotic to $C_{kl}\times\R$, where
$C_{kl}=\{|x|=|y|\}\subset\R^{k+1}\times\R^{l+1}$ and $k,l\geq1$.
Our proof based on adapting Simon's method~\cite{Simon89} to suitable extensions
of the anisotropies of Mooney and Yang~\cite{MY1}. Moreover, we show that the entire solution $u$ satisfies
$\sup_{B_R}|\nabla u|\sim R^\mu$ as $R\to\infty$,
where $\mu>0$ is the decay exponent of the Mooney--Yang
minimizing leaves as they approach $C_{kl}$.
\end{abstract}

\maketitle

\section{Introduction}\label{sec:introduction}

The classical Bernstein problem asks whether an entire minimal graph over
$\R^n$ is necessarily a hyperplane. In a series of beautiful works,
Fleming~\cite{Fleming}, De Giorgi~\cite{DeGiorgi}, Almgren~\cite{Almgren}
and Simons~\cite{Simons} gave an affirmative answer for $n\leq7$.
It is worth pointing out that Bombieri--De Giorgi--Giusti~\cite{BDGG}
settled the problem by constructing counterexamples for $n\geq8$
starting from the Simons cone
$C_{33}=\{(x,y)\in\R^4\times\R^4:|x|=|y|\}$.

More generally, let $\Phi$ be a uniformly elliptic integrand on
$\R^{n+1}$. Such integrands arise in models of crystal surfaces and
in Finsler geometry. We assume that $\Phi$ is even, positive,
one-homogeneous and smooth on $\mathbb S^n$, and that $\{\Phi<1\}$
is uniformly convex. We consider the anisotropic area functional
\begin{equation}\label{eq:energy}
 A_\Phi(\Sigma)=\int_\Sigma\Phi(\vec\nu)\dd A,
\end{equation}
where $\vec\nu$ is the unit normal to $\Sigma\subset\R^{n+1}$.
For a graph $z=u(X)$, the corresponding Euler--Lagrange equation is
\begin{equation}\label{eq:graph-eq}
 \operatorname{div}(D\Psi(Du))=\Psi_{ij}(Du)u_{ij}=0,
\end{equation}
where $\Psi(p)=\Phi(p,-1)$.

Thus the natural anisotropic Bernstein problem asks whether critical
points of $A_\Phi$ which are graphs of functions defined on all of
$\R^n$ are necessarily hyperplanes. An affirmative answer was given
by Jenkins~\cite{Jenkins} in dimension two, by Simon~\cite{Simon77}
in dimension three and recently by Chen--Lan~\cite{ChenLan} for
$n\leq7$ under the assumption that $\Phi$ is sufficiently close to
the area integrand in $C^2(\mathbb S^n)$.

In this paper, we are mainly interested in the negative answer.
In this direction, there are two inspiring results of Mooney and Yang.
In~\cite{MY2}, they constructed a nonaffine entire anisotropic minimal
graph over $\R^4$ starting from the Clifford cone $C_{11}$.
Inspired by the construction of the Bombieri--De Giorgi--Giusti (BDGG)
graph, they used odd reflection and the restacking method. They chose
an anisotropy far from the area integrand for which the minimizing
leaves have a prescribed decay exponent. More generally, in~\cite{MY1},
they constructed uniformly elliptic integrands $\bar\Psi$ on $\R^n$
for which each side of the Lawson cone $C$ is foliated by
$A_{\bar\Psi}$-minimizers. For each leaf $\Sigma$ in either foliation,
\[
 \operatorname{dist}(\Sigma\cap\partial B_r,C)
 =ar^{-\mu}+o(r^{-\mu})\quad\text{as }r\to\infty,
\]
where $a>0$ depends on $\Sigma$ and $\mu>0$ is the same on both sides. Here $k,l\geq1$, $n=k+l+2$ and $X=(x,y)\in\R^{k+1}\times\R^{l+1}$. Set
\begin{equation}\label{eq:cone}
 C=C_{kl}=\{|x|=|y|\},\quad E_+=\{|y|>|x|\},\quad E_-=\{|x|>|y|\}.
\end{equation}

\medskip
\noindent\textbf{Conjecture (Mooney--Yang~\cite[Conjecture~3.1]{MY1}).}
\emph{For each $\bar\Psi$ constructed in \cite[Theorem~1.3]{MY1}, there
exist a uniformly elliptic extension $\Phi$ of $\bar\Psi$ to $\R^{n+1}$
and a nonaffine entire solution $u$ of \eqref{eq:graph-eq} whose graph
is asymptotic to $C\times\R$. Moreover,}
\[
 \sup_{B_R}|\nabla u|\sim R^\mu\quad\text{as }R\to\infty.
\]

The motivation for this conjecture comes from the work of
Simon~\cite{Simon89}, who constructed entire minimal graphs asymptotic
to cylinders over strictly minimizing isoparametric cones with an
isolated singularity at the origin. Although Simon considered a more
general class of cones, his method suggests how to overcome the
difficulties in lifting a nonsymmetric cone to an entire graph.

Recall that in their construction of the entire graph asymptotic to
$C_{11}\times\R$, Mooney--Yang~\cite{MY2} perturbed the minimizing
leaves and adjusted their vertical spacing to obtain a supersolution and a subsolution in
$E_+$. By symmetry, the solutions of their Dirichlet problems satisfy $u_j(y,x)=-u_j(x,y)$ and hence vanish on $C_{11}$.
Thus it suffices to compare $u_j$ with the two barriers in $E_+$.
However, when $k\ne l$, we can no longer use odd reflection to
construct $u_j$. We use Simon's method and solve Dirichlet problems
in $B_1^n$. In his analysis of the blow-up limits, Simon used the
uniqueness result of Hardt--Simon~\cite{HS} to identify the bases of
the limiting cylinders in $\R^n$ with leaves of the foliation.
Hence the existence of an entire graph reduces to ruling out walls
in the blow-up limits.

In this paper, we first use this method to construct, for a suitable
anisotropy $\Phi$, an entire $A_\Phi$-minimal graph in $\R^{n+1}$
asymptotic to $C_{kl}\times\R$. Furthermore, we obtain the gradient
growth estimate for this graph, thus proving the conjecture of
Mooney and Yang.

\begin{theorem}\label{thm:construction}
There exist a smooth uniformly elliptic integrand $\Phi$ on $\R^{n+1}$
with $\Phi(\cdot,0)=\bar\Psi$ and a smooth nonaffine entire solution
$u$ of \eqref{eq:graph-eq} with the following properties.
\begin{enumerate}[label=\textup{(\roman*)},leftmargin=2em]
\item The subgraph $\{(X,z):z<u(X)\}$ minimizes $A_\Phi$ under
compactly supported perturbations. The function $u$ is
$O(k+1)\times O(l+1)$-invariant, nonincreasing in $|x|$ and
nondecreasing in $|y|$.

\item As $R\to\infty$, we have
$R^{-1}\{z<u\}\longrightarrow E_+\times\R$ in $L^1_{\mathrm{loc}}$.
The boundaries of the rescaled subgraphs converge locally in
Hausdorff distance to $C\times\R$ and smoothly with multiplicity one
on compact subsets of $(C\setminus\{0\})\times\R$.

\item The solution $u$ can be normalized so that $u(0)=0$,
$\nabla u(0)=0$ and $\max_{\overline{B_1}}|\nabla u|=1$.
\end{enumerate}
\end{theorem}

Here $\bar\Psi$ is as in Section~\ref{sec:leaves}, $\Phi$ is its
extension constructed in Section~\ref{sec:extension}, and
$\Psi(p)=\Phi(p,-1)$ is the graph integrand in \eqref{eq:graph-eq}.

\begin{theorem}\label{thm:growth}
Let $u$ be the solution constructed in Theorem~\ref{thm:construction}
and let $\mu$ be the decay exponent defined in \eqref{eq:roots}.
There is a constant $c>0$ such that, for all sufficiently large $R$,
\begin{equation}\label{eq:main-growth}
 cR^\mu\leq\sup_{B_R}|\nabla u|\leq c^{-1}R^\mu.
\end{equation}
\end{theorem}

\medskip
\noindent\textbf{Further discussion.}

\begin{enumerate}[label=\textup{(\arabic*)},leftmargin=2em,itemsep=\smallskipamount]
\item In particular, when $k=l=1$, Theorem~\ref{thm:construction}
gives another counterexample to the anisotropic Bernstein problem in
dimension four with a different anisotropy
(see Section~\ref{sec:extension} and~\cite{MY2}).
Recently, for the classical area functional, Y.~Wang~\cite{WangBDGG}
proved uniqueness of the BDGG graph with multiplicity-one blow-down
$C_{33}\times\R$. Wang also mentions a related rigidity result of
Du, Su, Wang, Yang and Zhao for minimizing Lawson cones, seeing the references in \cite{WangBDGG}.
Thus it is natural to ask whether, for a fixed $\Phi$, the entire
graph in $\R^{n+1}$ obtained by lifting $C_{kl}$ is unique under
the radial monotonicity and rotational symmetry assumptions in
Theorem~\ref{thm:construction}, up to vertical translation and dilation.

\item For general $\Phi$, Yang~\cite{YangGap} recently showed that
every nonaffine entire solution satisfies
$\sup_{B_R}|\nabla u|\gtrsim R^\alpha$
for some $\alpha=\alpha(n,\Phi)>0$.
Since the exponent $\mu$ in Theorem~\ref{thm:growth}
can be arbitrarily small, our examples show that the
dependence of $\alpha$ on $\Phi$ is necessary.

\item It is worth mentioning that the gradient estimate for an entire
graph is useful in the study of the $\varepsilon$-analogue of the
Bernstein problem, also known as the De Giorgi problem.
In a very interesting example, del Pino, Kowalczyk and Wei~\cite{DKW}
gave a negative answer by gluing a transition layer
near a large dilation of the BDGG graph. They needed the more precise
asymptotic estimate $|\nabla u_{\mathrm{BDGG}}(X)|\sim |X|^2$ for
large $|X|$ (note that $-2$ is the indicial root corresponding to the
slower radial decay on the Simons cone $C_{33}$). The gradient estimate is used to prove monotonicity. On the other hand, for the anisotropic De Giorgi problem, in joint work with Lu and
Wu~\cite{LWWW}, the second and third authors constructed a monotone
solution of the anisotropic Allen--Cahn equation in $\R^5$ which is
not one-dimensional. Starting from the Mooney--Yang foliation on
either side of $C_{11}$, they obtained a global minimizer in $\R^4$
and applied the Jerison--Monneau lifting argument~\cite{JM}.
This construction does not show that the nodal set is close to the
Mooney--Yang entire graph over $\R^4$. For the graph and the
anisotropy $\Phi$ in Theorem~\ref{thm:construction}, can one directly
construct a monotone solution of the anisotropic Allen--Cahn equation
in $\R^{n+1}$ whose nodal set lies near a large dilation of this graph?
\end{enumerate}

\medskip
\noindent\textbf{Strategy of the proof and the organization.}
In Section~\ref{sec:prelim}, we first recall the minimizing leaves
constructed by Mooney--Yang~\cite[Theorem~1.3]{MY1} on both sides
of the Lawson cone $C_{kl}$. We then introduce a uniformly elliptic
extension of their anisotropic integrand adapted to our setting
(cf.~\cite[Section~3]{MY2}). To identify the possible walls, we prove
a monotonicity formula for invariant stationary boundaries in $\R^n$
and classify the invariant $A_{\bar\Psi}$-minimizers. This classification
takes the place of the one-sided uniqueness result of
Hardt--Simon~\cite[Theorem~2.1]{HS} in Simon's argument.
In $\R^{n+1}$ we prove a separate comparison result at the
singular axis of $C\times\R$. Finally, we recall Simon's
cylindrical estimate~\cite[Theorem~1]{Simon89}, which we use to
exclude walls in Section~\ref{sec:construction}.

In Section~\ref{sec:construction}, we prove
Theorem~\ref{thm:construction} following the method of
Simon~\cite[Section~6]{Simon89}. We solve \eqref{eq:graph-eq} in $B_1\subset\R^n$
with boundary values $u_j=j(|y|^2-|x|^2)$ on $\partial B_1$.
The two barriers $j(2|y|^2-1)$ and $j(1-2|x|^2)$ give a boundary
gradient estimate and allow us to prove the radial monotonicity
of $u_j$ by comparison.
To obtain a nontrivial limit as
$j\to\infty$, we choose a blow-up scale at which the gradient can
be normalized as in Theorem~\ref{thm:construction}\textup{(iii)}.
Viewing the subgraphs as sets of locally finite
perimeter and using compactness in $BV_{\mathrm{loc}}$, we obtain
a minimizing generalized subgraph in $\R^{n+1}$.

The limiting function $v$ may take the values $+\infty$
and $-\infty$. We call the boundaries of the sets
$\{v=+\infty\}$ and $\{v=-\infty\}$ in $\R^n$
\emph{walls}. By the classification in
Section~\ref{p:minimizing-facts}, each wall is a leaf
$\Sigma_s$, possibly the cone itself. The comparison
at the singular axis in Section~\ref{p:axis-comparison}, together
with the strong maximum principle of Solomon--White~\cite{SW},
rules out contact with the cylinders over these walls at finite
heights. We thus obtain a smooth graph over a possibly proper
domain in $\R^n$, with infinite boundary values along the walls.

If walls exist, we can write the boundary of the limiting subgraph
as a normal graph over $C_{kl}\times\R$ outside a suitable
neighbourhood of the singular axis. We then apply Simon's
cylindrical estimate in Section~\ref{p:cylindrical-equation}
to rule out the walls and hence obtain an entire graph.
The case of a single wall requires a separate argument.
(For $k=l$ and $\phi=\psi$, odd symmetry excludes this case for
the limit of the normalized solutions.) Finally, we show that every blow-down is a cylinder and
hence must be $E_+\times\R$ by the classification in
Section~\ref{p:minimizing-facts}.

In Section~\ref{sec:growth}, we prove Theorem~\ref{thm:growth}.
Write the end of $\{u=z\}$ as a normal graph $h(r,z)$ over $C$.
Since $|\nabla u|=\sqrt{1+h_r^2}/h_z$ and $r^{-\mu}$ is a Jacobi
field on $C\times\R$, we consider $W=r^\mu h_z$. Following
Simon~\cite{Simon89}, we derive an ODE for the weighted average
$M_t(s)$ of $W$ over semicircles of radius $s$ centred at $(0,t)$.

The key estimate is Proposition~\ref{g:mean-prop}\textup{(ii)}.
A preliminary bound for $h_z$ controls the $z$-derivatives in the
equation for $h$. By the $O(k+1)\times O(l+1)$ symmetry, for each
fixed $z$, $h$ satisfies a perturbation of the ODE for the minimizing
leaves. The two roots of its linearization at $C$ give power decay
of the relative error in the equation for $M_t$. This error is
integrable with respect to $\dd s/s$, which removes the
$\varepsilon$-loss in Simon's estimates.

We prove that $M_0(s)$ has a positive limit. Hence $W(s,0)\sim1$
for large $s$. Given $t=u(X)$, we use Harnack's inequality for $\vec\nu_z$ to move
along $\{u=t\}$ to a radius $s\sim |X|$ where the normal graph
representation holds. If $|t|\leq2s$, Harnack's inequality gives
$W(s,t)\sim W(s,0)$. If $|t|>2s$, we first compare the averages
centred at $(0,t)$ and then apply Harnack's inequality at radius
$|t|/2$ to obtain
\[
 W(s,t)\gtrsim W(|t|/2,t)\sim W(|t|/2,0)\sim1.
\]
This gives the upper bound in \eqref{eq:main-growth}. The lower
bound follows by taking $t=0$.

\section{Preliminaries}\label{sec:prelim}
Throughout the paper, we write $a\lesssim b$ if $a\leq Kb$, for some $K>0$, and $a\sim b$ if both
$a\lesssim b$ and $b\lesssim a$.

\subsection{The minimizing foliation}\label{sec:leaves}

We choose the same anisotropy $\bar\Psi$ as in
Mooney--Yang~\cite[Section~2.1]{MY1}, defined by a pair of positive,
smooth, even, locally uniformly convex one-variable functions
$\phi$ and $\psi$ on $\R$ as follows.
\begin{equation}\label{eq:profiles}
 \bar\Psi(x,y)=
 \begin{cases}
 |y|\phi(|x|/|y|), & (x,y)\in E_+,\\
 |x|\psi(|y|/|x|), & (x,y)\in E_-.
 \end{cases}
\end{equation}
Mooney and Yang showed that
there are two $A_{\bar\Psi}$-stationary hypersurfaces
\begin{equation}\label{p:stationary-leaves}
 \Sigma_+=\{|y|=\sigma_+(|x|)\}\subset E_+,\quad
 \Sigma_-=\{|x|=\sigma_-(|y|)\}\subset E_-,
\end{equation}
where $\sigma_\pm$ are smooth even functions on $\R$ with
$\sigma_\pm(t)>t$ for $t\geq0$. By dilation we take $\sigma_\pm(0)=1$.

Since $\Sigma_\pm$ are critical points of $A_{\bar\Psi}$,
$\sigma_\pm$ satisfy the following second-order ODEs
(see \cite[Section~2.3]{MY1}). For $\sigma=\sigma_+$ we have
\begin{equation}\label{p:profile-ode}
 \begin{gathered}
 G_+(\sigma)(t):=\sigma''(t)
 +kP(\sigma'(t))\frac{\sigma'(t)}{t}
 +lQ(\sigma'(t))\frac{1}{\sigma(t)}=0,\qquad t>0,\\
 P(s):=\frac{\phi'(s)}{s\phi''(s)},\quad
 Q(s):=\frac{s\phi'(s)-\phi(s)}{\phi''(s)}.
 \end{gathered}
\end{equation}
The equation $G_-(\sigma_-)=0$ follows by interchanging $k$ and $l$
and replacing $\phi$ by $\psi$.

By \cite[Lemma~2.1, Remark~2.2 and Section~2.4]{MY1}, we have
\begin{equation}\label{p:profile-normalization}
 \phi(1)=\psi(1)=1,\quad
 \phi'(1)=\frac{l}{k+l},\quad \psi'(1)=\frac{k}{k+l},\quad
 \phi''(1)=\psi''(1)=:K>0.
\end{equation}
To describe the asymptotic behavior of the leaves, we
linearize \eqref{p:profile-ode} at the cone $\sigma(t)=t$
and obtain
\[
 v''+\frac{k+l}{t}v'+\frac{\lambda}{t^2}v=0,
 \quad
 \lambda:=\frac{kl}{(k+l)K}
 <\frac{(k+l-1)^2}{4}.
\]
The two linearly independent solutions are $t^{-\mu}$
and $t^{-\mu-\beta}$, where
\begin{equation}\label{eq:roots}
 \mu=\frac{k+l-1}{2}
 -\sqrt{\frac{(k+l-1)^2}{4}-\lambda},
 \quad
 \beta=k+l-1-2\mu>0.
\end{equation}
By Mooney--Yang~\cite[Lemma~2.1]{MY1}, the functions $\sigma_\pm$
are convex, $0<\sigma_\pm'(t)<1$ for $t>0$, and
for some $a_\pm>0$,
\begin{equation}\label{p:leaf-asymptotics}
 \sigma_\pm(t)=t+a_\pm t^{-\mu}+o(t^{-\mu}),
 \quad \text{as }t\to\infty.
\end{equation}

The dilations of $\Sigma_\pm$ foliate $E_\pm$ by
$A_{\bar\Psi}$-minimizers~\cite[Theorem~1.3 and Remark~1.4]{MY1}.
Write $\Sigma_s=|s|\Sigma_\pm$ for $\pm s>0$
and $\Sigma_0=C$. Let
\[
 E_s=
 \begin{cases}
 \{|y|>s\sigma_+(|x|/s)\},&s>0,\\
 E_+,&s=0,\\
 \{|x|<|s|\sigma_-(|y|/|s|)\},&s<0.
 \end{cases}
\]

\begin{figure}[!htbp]
\centering
\begin{tikzpicture}[x=1.19cm,y=1.19cm,>=Stealth,font=\small,
                    line cap=round,line join=round]
 \def\leafAxes{%
  \draw[gray!70,thin] (0,3.4)--(3.4,3.4)--(3.4,0);
  \draw[->] (0,0)--(3.65,0) node[right] {$|x|$};
  \draw[->] (0,0)--(0,3.65) node[above] {$|y|$};
  \node[below left] at (0,0) {$0$};
 }
 \pgfmathsetmacro{\leafEnd}{sqrt(3.4^2-1.4^2)}
 \begin{scope}
  \def\leafArc{plot[domain=0:\leafEnd,samples=75]
                    ({sqrt(\x*\x+1.4^2)},\x)}
  \fill[leafgreen!12] \leafArc --(3.4,3.4)--(0,3.4)--(0,0)--cycle;
  \leafAxes
  \draw[thick,densely dashed] (0,0)--(3.4,3.4);
  \draw[leafgreen,thick] \leafArc;
  \fill[leafgreen] (1.4,0) circle[radius=1.35pt];
  \node[below] at (1.4,0) {$|s|$};
  \node[leafgreen] at (.76,2.53) {$E_s$};
  \node at (1.58,2.02) {$C$};
  \draw[leafgreen,thin] ({sqrt(1.4^2+1.2^2)},1.2)--(2.35,.99);
  \node[leafgreen] at (2.61,.91) {$\Sigma_s$};
  \node at (1.7,-.73) {(a) $s<0$};
 \end{scope}

 \begin{scope}[shift={(4.65,0)}]
  \fill[leafgreen!12] (0,0)--(3.4,3.4)--(0,3.4)--cycle;
  \leafAxes
  \draw[leafgreen,thick] (0,0)--(3.4,3.4);
  \node[leafgreen] at (.96,2.53) {$E_0=E_+$};
  \node[leafgreen,rotate=45] at (2.08,1.54) {$\Sigma_0=C$};
  \node at (1.7,-.73) {(b) $s=0$};
 \end{scope}

 \begin{scope}[shift={(9.30,0)}]
  \def\leafArc{plot[domain=0:\leafEnd,samples=75]
                    (\x,{sqrt(\x*\x+1.4^2)})}
  \fill[leafgreen!12] \leafArc --(0,3.4)--cycle;
  \leafAxes
  \draw[thick,densely dashed] (0,0)--(3.4,3.4);
  \draw[leafgreen,thick] \leafArc;
  \fill[leafgreen] (0,1.4) circle[radius=1.35pt];
  \node[left] at (0,1.4) {$s$};
  \node[leafgreen] at (.76,2.53) {$E_s$};
  \node at (2.02,1.58) {$C$};
  \draw[leafgreen,thin] (1.46,{sqrt(1.4^2+1.46^2)})--(1.63,2.59);
  \node[leafgreen] at (1.68,2.81) {$\Sigma_s$};
  \node at (1.7,-.73) {(c) $s>0$};
 \end{scope}
\end{tikzpicture}
\caption{}
\label{fig:foliation}
\end{figure}

Thus $\partial E_s=\Sigma_s$, and the sets $E_s$
are strictly decreasing with respect to $s$.

Orient each leaf $\Sigma_s$ by the outer unit normal
of $E_s$. As observed in \cite[Remark~1.6]{MY1}, the
corresponding anisotropic normal vector field
\begin{equation}\label{p:calibration}
 Z(X)=D\bar\Psi(\vec\nu(X)),\quad
 \vec\nu(X)=\vec\nu_{E_s}(X)\quad\text{for }X\in\Sigma_s\setminus\{0\},
\end{equation}
is divergence free in the distributional sense. By convexity and homogeneity, for any unit vector $\xi$, $ Z(X)\cdot\xi\leq\bar\Psi(\xi),$ with equality if and only if $\xi=\vec\nu(X)$ by strict
convexity. Thus $Z$ is a \emph{common calibration} of all
$E_s$, including $E_0$.

\subsection{Choice of integrand}\label{sec:extension}

Recall that $\Psi(p)=\Phi(p,-1)$ is the graph integrand
in \eqref{eq:graph-eq}. Given $\bar\Psi$ as in
Section~\ref{sec:leaves}, we now choose $\Psi$ so that
the extension
\begin{equation}\label{p:extension-definition}
 \Phi(p,z)=
 \begin{cases}
 |z|\Psi(p/|z|),&z\ne0,\\
 \bar\Psi(p),&z=0,
 \end{cases}
\end{equation}
is smooth and uniformly elliptic
(cf.~\cite[(26)]{MY2}).

The radial coefficient in the linearized equation on
$C\times\R$ is determined by $\bar\Psi$. We choose $\Psi$
so that the vertical coefficient agrees with it
(see Section~\ref{p:cylindrical-equation}).
To this end, consider an extension of the form
$\Phi(p,z)=\sqrt{\bar\Psi(p)^2+az^2}$ near the equator of $\mathbb S^n$,
where $a>0$. At a regular point of $C$, let $\vec\nu$ be the unit normal vector and $e_r$ the radial unit vector. By \eqref{eq:profiles} and
\eqref{p:profile-normalization},
\[
 D^2\bar\Psi(\vec\nu)[e_r,e_r]=2\sqrt2\,\phi''(1)=2\sqrt2 K,\quad
 \Phi_{zz}(\vec\nu,0)=\frac{a}{\bar\Psi(\vec\nu)}=\sqrt2\,a.
\]
We therefore take $a=2K$ and require
\begin{equation}\label{p:equatorial-extension}
 \Phi(p,z)=\sqrt{\bar\Psi(p)^2+2Kz^2}\qquad\text{for }|p|\geq2|z|.
\end{equation}

By homogeneity, \eqref{p:equatorial-extension} is equivalent to
\[
 \Psi(p)=\sqrt{\bar\Psi(p)^2+2K}
 \qquad\text{for }|p|\geq2.
\]
Since $\bar\Psi^2$ need not be $C^2$ at the origin,
we modify the above expression in $B_2$ to obtain a
smooth, locally uniformly convex function $\Psi$.
Following \cite[Remark~3.2]{MY2}, we set
\[
 \Psi(p)=F(\bar\Psi(p))+\epsilon\chi(p)|p|^2.
\]
Here $F$ is smooth, even and convex on $\R$, constant near zero
and equal to $\sqrt{s^2+2K}$ for $s\geq\min_{\mathbb S^{n-1}}\bar\Psi$.
The smooth radial cutoff $\chi$ equals one on $B_1$ and zero outside $B_2$.
The first term is smooth and convex, with positive definite Hessian
for $|p|\geq1$. The quadratic term gives uniform convexity on $B_1$.
Thus $\Psi$ is locally uniformly convex for small $\epsilon>0$.
As in the proof of \cite[Proposition~3.1]{MY2}, $\Phi$ is a smooth
uniformly elliptic integrand, invariant under $O(k+1)\times O(l+1)$
and even in $z$.

For the Dirichlet problem in Section~\ref{sec:construction},
we record the following estimates. In particular, the Hessian
of $\Psi$ is comparable to that of the classical area integrand
$\Psi_0(p)=\sqrt{1+|p|^2}$.

\begin{lemma}
There exist constants $c,C>0$ such that for all $p,e\in\R^n$,
\begin{equation}\label{p:graph-density-estimates}
 \begin{gathered}
 |\Psi(p)-\bar\Psi(p)|+|D\Psi(p)|\leq C,\quad
 p\cdot D\Psi(p)\geq c|p|-C,\\
 D^2\Psi(p)[e,e]\sim D^2\Psi_0(p)[e,e]
 =\frac{1}{\sqrt{1+|p|^2}}
 \left(|e|^2-\frac{(p\cdot e)^2}{1+|p|^2}\right).
 \end{gathered}
\end{equation}
\end{lemma}

\begin{proof}
Recall that $\Psi(p)=\Phi(p,-1)$ and $\bar\Psi(p)=\Phi(p,0)$.
The first estimate follows from the boundedness of $D\Phi$.
Taking $\xi=(p,-1)$ in Euler's identity
$D\Phi(\xi)\cdot\xi=\Phi(\xi)$, we obtain
\[
 p\cdot D\Psi(p)=\Phi(p,-1)+\Phi_z(p,-1)
 \geq c|p|-C.
\]
Finally, let $\eta=(e,0)$. Since $D^2\Phi(\xi)\xi=0$,
projecting $\eta$ onto $\xi^\perp$ and using the ellipticity
and homogeneity of $\Phi$ gives
\[
 D^2\Psi(p)[e,e]
 =D^2\Phi(\xi)[\eta,\eta]
 \sim\frac{1}{|\xi|}
 \left(|\eta|^2-\frac{(\xi\cdot\eta)^2}{|\xi|^2}\right)
 =D^2\Psi_0(p)[e,e].
\]
\end{proof}

By convexity and evenness in $z$, $\Phi(p,z)\geq\bar\Psi(p)$.
Thus $(Z,0)$, with $Z$ as in \eqref{p:calibration}, calibrates
every $E_s\times\R$. If $u$ is a smooth solution of
\eqref{eq:graph-eq} in $\Omega$, the field $D\Phi(-Du,1)$ is
divergence free in $\Omega\times\R$ and calibrates the subgraph of $u$.

\subsection{Monotonicity and classification of invariant minimizers}
\label{p:minimizing-facts}

In Section~\ref{sec:construction}, the limits of the normalized graphs may have infinite boundary values. To identify the possible walls, we need to classify the bases of certain minimizing cylinders in \(\mathbb R^{n+1}\). This reduces to the classification of invariant \(A_{\bar\Psi}\)-minimizers in \(\mathbb R^n\).

We take $(N,F)=(n,\bar\Psi)$ or $(n+1,\Phi)$
and let $\Omega\subset\R^N$ be open. A set $E\subset\Omega$ has
\emph{locally finite perimeter} in $\Omega$ if
$\chi_E\in BV_{\mathrm{loc}}(\Omega)$. For open $U\Subset\Omega$,
the \emph{anisotropic perimeter} of $E$ in $U$ is
\[
 A_F(E;U)=\int_{\partial^*E\cap U} F(\vec\nu_E)\dd\mathcal H^{N-1},
\]
where $\partial^*E$ is the reduced boundary of $E$ and $\vec\nu_E$ is
the outer measure-theoretic unit normal, so that $D\chi_E=-\vec\nu_E|D\chi_E|$.
We say that $E$ \emph{minimizes} $A_F$ in $\Omega$ if
$A_F(E;U)\leq A_F(E';U)$ for every such $U$ and every set $E'$
of locally finite perimeter with $E\triangle E'\Subset U$.
We take $\Omega=\R^N$ unless otherwise specified.

For $v\in BV_{\mathrm{loc}}(\Omega)$, we define its
\emph{anisotropic total variation} by
\[
 |Dv|_F(U):=\int_U F\left(\frac{\mathrm d Dv}{\mathrm d|Dv|}\right)\dd|Dv|.
\]
In particular, $|D\chi_E|_F(U)=A_F(E;U)$ since $F$ is even.
The \emph{anisotropic coarea formula} gives
\begin{equation}\label{p:coarea}
 |Dv|_F(U)=\int_{\R} A_F(\{v>t\};U)\dd t.
\end{equation}

We identify $E$ and $E'$ if $|E\triangle E'|=0$, and write
$E_j\to E$ in $L^1_{\mathrm{loc}}(\Omega)$ if
$|(E_j\triangle E)\cap U|\to0$ for every open $U\Subset\Omega$.
We call $E$ \emph{nontrivial} if $|E|>0$ and $|\Omega\setminus E|>0$.
A \emph{cylinder} in $\R^{n+1}$ is a set of the form $G\times\R$,
where $G\subset\R^n$ is its \emph{base}.

For a minimizer $E$, we write $\partial E:=\operatorname{spt}|D\chi_E|$
in $\Omega$. By the density estimates below, the points of density
one and zero of $E$ form two open sets in $\Omega$ with common
boundary $\partial E$. We use these sets as representatives of
$E$ and $\Omega\setminus E$, respectively.

We recall some standard results from geometric measure theory that
we will use repeatedly.

\begin{enumerate}[label=\textup{(F\arabic*)},ref=F\arabic*,
leftmargin=2.8em,itemsep=2pt]
\item\label{p:compactness}
\emph{Compactness}~\cite{DPM,SSA}.
Let $E_j$ minimize $A_F$ in domains $\Omega_j$ exhausting $\Omega$.
After passing to a subsequence, $E_j\to E$ in $L^1_{\mathrm{loc}}(\Omega)$
for some $A_F$-minimizer $E$ in $\Omega$, and
\[
 |D\chi_{E_j}|\rightharpoonup |D\chi_E|
 \quad\text{and}\quad
 |D\chi_{E_j}|_F\rightharpoonup |D\chi_E|_F
 \quad\text{as Radon measures in }\Omega.
\]
The boundaries $\partial E_j$ converge to $\partial E$ locally in
Hausdorff distance and smoothly with multiplicity one near each
regular point of $\partial E$.

\item\label{p:density}
\emph{Density estimates}~\cite{DPM}.
If $E$ minimizes $A_F$ in $B_\rho(P)$, then
$A_F(E;B_\rho(P))\leq C\rho^{N-1}$. If also $P\in\partial E$, then
\[
 c|B_\rho|\leq |E\cap B_\rho(P)|\leq(1-c)|B_\rho|.
\]
Here $c,C>0$ depend only on $N$ and the ellipticity bounds for $F$.

\item\label{p:singular}
\emph{Regularity off the axes}~\cite{SSA}.
For any $A_F$-minimizer $E$ in $\Omega$,
$\mathcal H^{N-3}(\operatorname{sing}\partial E)=0$.
If $E$ is $O(k+1)\times O(l+1)$-invariant, then $\partial E$ is
smooth wherever $|x||y|>0$. Indeed, a singular point with $|x||y|>0$ would give rise
to an entire singular orbit
$\mathbb S^k(|x|)\times\mathbb S^l(|y|)$
of dimension $n-2\geq N-3$, contradicting the above
regularity estimate.

\item\label{p:maximum}
\emph{Strong maximum principle}~\cite{SW}.
If a minimizing boundary $\partial E$ touches a smooth
$A_F$-stationary hypersurface $M$ from one side at $P$, then
$M\cap B_\rho(P)\subset\partial E$ for some $\rho>0$.
\end{enumerate}

\begin{remark}
We define minimality among sets of locally finite perimeter,
while \cite{SSA} allows a larger class of competitors,
that is integral currents with orientation and integer
multiplicities. The former implies the latter by
\eqref{p:coarea}. Indeed, by coning, any current competitor in a ball
$B\Subset\Omega$ can be written as $\partial\llbracket w\rrbracket$,
where $w=\chi_E+v$ for some integer-valued $v\in BV_c(B)$.
Since $\{w>t\}$ is a competitor for $E$ for $0<t<1$, we have
\[
 |Dw|_F(B)\geq\int_0^1 A_F(\{w>t\};B)\dd t
 \geq A_F(E;B).
\]
\end{remark}

\smallskip
\noindent\textbf{Monotonicity formula.}
We now work in $\R^n=\R^{k+1}\times\R^{l+1}$ and use \emph{invariant} to mean
$O(k+1)\times O(l+1)$-invariant.

The usual area monotonicity formula is unavailable for
general anisotropic integrands. However, in our setting, the symmetry reduces the problem to two dimensions, allowing us to choose a suitable radius function. We establish below a monotonicity formula which will be
used in the classification of invariant minimizers
and may be of independent interest.

Let $F$ be any smooth uniformly elliptic invariant and one-homogeneous integrand
on $\R^n$. Denote as $F(x,y)=f(|x|,|y|)$, where $f$ is even in each variable. For $X=(x,y)\in\mathbb R^n$, set $p=(|x|,|y|)\in\mathbb R^2$ and $J(s,t)=(-t,s).$

For a profile curve $\gamma$ in the $(|x|,|y|)$-plane,
the anisotropic length element is
\[
 f\left(\frac{J\dot\gamma}{|\dot\gamma|}\right)
 |\dot\gamma|\dd t=f(J\dot\gamma)\dd t.
\]
Therefore we use the norm $v\mapsto f(Jv)$ to measure anisotropic distance from the origin and set
\[
 \rho(X)=f(Jp)=f(|y|,|x|),\quad
 U_R=\{X\in\R^n:\rho(X)<R\}.
\]
Note that $\rho$ is smooth away from the origin
and positively one-homogeneous.

\begin{proposition}\label{p:monotonicity}
Let $G\subset\R^n$ be an invariant set of locally finite
perimeter and its boundary is stationary for $A_F$. Then
\[
 \Theta(R):=R^{1-n}A_F(G;U_R)
\]
is nondecreasing in $R$. More precisely, for almost every
$0<r<R$, we have
\begin{equation}\label{p:monotonicity-identity}
 \Theta(R)-\Theta(r)
 =\int_{\partial^*G\cap\{r<\rho<R\}}
 \frac{(X\cdot\vec\nu_G)(DF(\vec\nu_G)\cdot D\rho(X))}
      {\rho(X)^n}\dd\mathcal H^{n-1}.
\end{equation}
Moreover, $\Theta$ is constant if and only if $G$ is a cone
with vertex at the origin.
\end{proposition}

\begin{proof}
\underline{Step 1.}
We first derive \eqref{p:monotonicity-identity}.
By stationarity, for any $Y\in C_c^1(\R^n;\R^n)$, we have
\[
 0=\int_{\partial^*G}
 \big[F(\vec\nu_G)\operatorname{div}Y
 -DF(\vec\nu_G)\cdot(DY)^T\vec\nu_G\big]
 \dd\mathcal H^{n-1}.
\]
Take $Y(X)=\zeta(\rho(X)) X$, where $\zeta\in C_c^\infty([0,\infty))$ be constant
in a neighbourhood of zero.

Since $\rho$
is one-homogeneous, we have
\[
 \begin{aligned}
 DY&=\zeta I+\zeta'X\otimes D\rho,\\
 \operatorname{div}Y
 &=n\zeta+\zeta'X\cdot D\rho=n\zeta+\rho\zeta',\\
 (DY)^T\vec\nu_G&=\zeta\vec\nu_G+\zeta'(X\cdot\vec\nu_G)D\rho.
 \end{aligned}
\]
Together with $DF(\vec\nu_G)\cdot\vec\nu_G=F(\vec\nu_G)$, this gives
\[
 0=\int_{\partial^*G}
 \big[((n-1)\zeta+\rho\zeta')F(\vec\nu_G)
 -\zeta'(X\cdot\vec\nu_G)(DF(\vec\nu_G)\cdot D\rho)\big]
 \dd\mathcal H^{n-1}.
\]

For $0<r<R$, consider the Lipschitz cutoff
\[
 \zeta(t)=
 \begin{cases}
 r^{1-n}-R^{1-n},&0\leq t\leq r,\\
 t^{1-n}-R^{1-n},&r<t<R,\\
 0,&t\geq R.
 \end{cases}
\]
A direct calculation gives, away from $\rho=r,R$,
\[
 \begin{aligned}
 (n-1)\zeta(\rho)+\rho\zeta'(\rho)
 &=(n-1)\big(r^{1-n}\chi_{U_r}-R^{1-n}\chi_{U_R}\big),\\
 -\zeta'(\rho)
 &=(n-1)\rho^{-n}\chi_{\{r<\rho<R\}}.
 \end{aligned}
\]
Extending $\zeta$ by the constant $\zeta(0)$ to
$(-\infty,0)$ and mollifying, we obtain
\eqref{p:monotonicity-identity} by dominated convergence
whenever $|D\chi_G|(\{\rho=r\})=|D\chi_G|(\{\rho=R\})=0,$ which holds for almost every $0<r<R$.

\smallskip
\noindent\underline{Step 2.}
It remains to show that
\[
 (X\cdot\vec\nu_G)(DF(\vec\nu_G)\cdot D\rho(X))\geq0,
\]
with equality if and only if $X\cdot\vec\nu_G=0$.

Since $k,l\geq1$, the axes are $\mathcal H^{n-1}$-null.
Away from the axes, invariance gives
\[
 \vec\nu_G=\left(v_1\frac{x}{|x|},v_2\frac{y}{|y|}\right)
\]
for some $v=(v_1,v_2)\in\mathbb S^1$.
Recall that $p=(|x|,|y|)$ and $\rho(X)=f(Jp)$.
By the chain rule,
\[
 X\cdot\vec\nu_G=p\cdot v,\quad
 DF(\vec\nu_G)\cdot D\rho(X)=Df(v)\cdot J^TDf(Jp).
\]

We claim that these two quantities have the same sign
for all nonzero $v\in\R^2$.
Indeed, by strict convexity of the unit ball of $f$
and evenness, we have
\[
 \begin{aligned}
 Df(v)\cdot J^TDf(Jp)=0
 &\iff Df(v)\parallel Df(Jp)\\
 &\iff v\parallel Jp\\
 &\iff p\cdot v=0.
 \end{aligned}
\]

Thus $Df(v)\cdot J^TDf(Jp)$ has a constant sign
on each of the two half-planes separated by $p^\perp$.
Since $Df$ is odd, it suffices to check the sign at
one point in $\{v:p\cdot v>0\}$.
Taking $v=J^TDf(Jp)$, Euler's identity gives
\[
 \begin{aligned}
 p\cdot v&=Jp\cdot Df(Jp)=f(Jp)>0,\\
 Df(v)\cdot J^TDf(Jp)&=Df(v)\cdot v=f(v)>0.
 \end{aligned}
\]
This proves the claim.
\end{proof}

\begin{remark}
Related monotonicity formulas were obtained by
Goering~\cite{Goering} for planar $\ell^p$
anisotropies and by Pham~\cite{Pham}
under a sign condition involving the dual norm.
As pointed out in~\cite{Pham}, a result of
Allard~\cite{Allard74} implies that in ambient
dimension at least three, this condition forces $F$
to be an ellipsoidal norm. 

In our case, rotational symmetry reduces the verification of the sign condition to two dimensions, where we can take
$\rho(X)=f(Jp)$ with $p=(|x|,|y|)\in\R^2$.
\end{remark}

\smallskip
\noindent\textbf{Classification of invariant minimizers.}
We now return to the integrands $\bar\Psi$ and $\Phi$
constructed in Sections~\ref{sec:leaves}
and~\ref{sec:extension}.

To identify the possible walls, Simon~\cite[proof of Lemma~6.1]{Simon89}
uses the one-sided uniqueness theorem of
Hardt--Simon~\cite[Theorem~2.1]{HS}.
For the same purpose, we classify all nontrivial invariant
$A_{\bar\Psi}$-minimizers in $\R^n$.
Here we assume rotational symmetry but do not require
the minimizing boundary to lie on one side of $C$.

By Proposition~\ref{p:monotonicity}, every blow-down
of $G$ is a cone. We then use stationarity and symmetry
to identify its boundary with $C$.
Smooth convergence implies that $\partial G$ meets
each sphere in a sequence of expanding spheres in a
single orbit. The common calibration then allows us
to recover the global profile of $\partial G$ from
its traces on these spheres.



\begin{proposition}
\label{p:classification}
Let $G\subset\R^n$ be nontrivial and invariant.
Suppose that either $G$ minimizes $A_{\bar\Psi}$
or $G\times\R$ minimizes $A_\Phi$.
Then there exists a unique $s\in\R$ such that
\[
 G=E_s\quad\text{or}\quad G=\R^n\setminus E_s.
\]
In particular, if $0\in\partial G$, then $\partial G=C$. In addition, if $\chi_G$ is nonincreasing in $|x|$
and nondecreasing in $|y|$, then $G=E_s$. In this case, $0\in\partial G$ implies $G=E_+$.
\end{proposition}

\begin{proof}
\noindent\underline{Step 1.}
Suppose that $G\times\R$ minimizes $A_\Phi$ in $\R^{n+1}$.
By slicing, $G$ has locally finite perimeter in $\R^n$.
Given a competitor $G'$ with $G\triangle G'\Subset B_R$,
we replace $G\times(-T,T)$ by $G'\times(-T,T)$,
leaving the cylinder unchanged elsewhere.
The replacement introduces two horizontal faces over
$G\triangle G'$ at $z=\pm T$, each of anisotropic area
$\Phi(e_z)|G\triangle G'|$, where $e_z$ is the vertical
unit vector. Since $\Phi(\cdot,0)=\bar\Psi$, minimality gives
\[
 2T A_{\bar\Psi}(G;B_R)
 \leq 2T A_{\bar\Psi}(G';B_R)
 +2\Phi(e_z)|G\triangle G'|.
\]
Dividing by $2T$ and letting $T\to\infty$, we obtain
\[
 A_{\bar\Psi}(G;B_R)\leq A_{\bar\Psi}(G';B_R).
\]
Thus $G$ minimizes $A_{\bar\Psi}$ in $\R^n$.

\smallskip
\noindent\underline{Step 2.}
We show that every blow-down of $G$ has boundary $C$.

Since $G$ is nontrivial and $\rho(X)\sim |X|$,
Proposition~\ref{p:monotonicity} and the perimeter bound
in \textup{(\ref{p:density})} give
\[
 0<\Theta(\infty):=\lim_{R\to\infty}\Theta(R)<\infty.
\]
Let $R_j\to\infty$. By \textup{(\ref{p:compactness})},
passing to a subsequence, we have
\[
 R_j^{-1}G\to G_\infty
 \quad\text{in }L^1_{\mathrm{loc}}(\R^n)
\]
for some invariant $A_{\bar\Psi}$-minimizer $G_\infty$.
Moreover, by convergence of the perimeter measures,
\[
 \frac{A_{\bar\Psi}(G_\infty;U_R)}{R^{n-1}}
 =\lim_{j\to\infty}\Theta(R_jR)
 =\Theta(\infty)
\]
for a.e. $R>0$, hence for every $R>0$ by left continuity.
By Proposition~\ref{p:monotonicity}, $G_\infty$ is
a nontrivial cone.

We claim that $\partial G_\infty=C$.
By \textup{(\ref{p:singular})}, $\partial G_\infty$
is smooth away from the axes. By \textup{(\ref{p:singular})}, $\partial G_\infty$
is smooth away from the axes. By conicality and symmetry,
its profile there consists of rays of the form $|y|=q|x|$, for $q>0.$ Fix any such ray. Interchanging $(x,k,\phi)$ and
$(y,l,\psi)$ if necessary, we may assume that $0<q\leq1$.
Substituting $\sigma(t)=qt$ into \eqref{p:profile-ode}
gives
\[
 (k+l)q\phi'(q)-l\phi(q)=0.
\]
The left-hand side vanishes at $q=1$ by
\eqref{p:profile-normalization} and is strictly increasing,
since
\[
 \frac{\dd}{\dd q}\big((k+l)q\phi'(q)-l\phi(q)\big)
 =k\phi'(q)+(k+l)q\phi''(q)>0.
\]
Thus $q=1$. Since $G_\infty$ is nontrivial and the
axes carry no perimeter, we conclude that
$\partial G_\infty=C$.

\smallskip
\noindent\underline{Step 3.}
Up to replacing $G$ by its complement, we may assume
that $G_\infty=E_+$.
We first show that, for all sufficiently large $j$,
$G$ has the same trace as some $E_{s_j}$
on $\partial B_{R_j}$, for some $s_j\in\R$.

Fix $\omega\in\mathbb S^k$ and $\omega'\in\mathbb S^l$.
The circular arc $(\cos\theta\,\omega,\sin\theta\,\omega')$,
$0\leq\theta\leq\pi/2$, meets $C$ transversely at $\theta=\pi/4$.
By \textup{(\ref{p:compactness})}, smooth convergence with
multiplicity one gives, for all large $j$, a unique nearby
intersection with $\partial(R_j^{-1}G)$ at $\theta=\theta_j$,
where $\theta_j\to\pi/4$.
Local Hausdorff convergence excludes any other intersections.
By invariance,
\[
 \partial G\cap\partial B_{R_j}
 =\big\{(|x|,|y|)=R_j(\cos\theta_j,\sin\theta_j)\big\}.
\]
Since $R_j^{-1}G\to E_+$ in $L^1_{\rm loc}$, the trace of $G$
on $\partial B_{R_j}$ is $\{\theta>\theta_j\}$, where
$(|x|,|y|)=R_j(\cos\theta,\sin\theta)$.

\begin{figure}[!htbp]
\centering
\begin{tikzpicture}[x=1.25cm,y=1.25cm,>=Stealth,font=\small,
                    line cap=round,line join=round]
 \def\thetaJ{50}
 \pgfmathsetmacro{\offsetJ}{-9*cos(2*\thetaJ)}
 \def\meridianCurves{%
   \begin{scope}
    \clip (0,0)--(3,0) arc (0:90:3)--cycle;
    \fill[leafgreen!12]
     plot[domain=0:3,samples=75] (\x,{sqrt(\x*\x+\offsetJ)})
     --(3,3.5)--(0,3.5)--cycle;
   \end{scope}
   \draw[thick,densely dashed] (0,0)--(3.33,3.33);
   \draw[leafblue,thick] (3,0) arc (0:90:3);
   \draw[leafgreen,thick,domain=0:3.13,samples=90]
    plot (\x,{sqrt(\x*\x+\offsetJ)});
   \coordinate (Pj) at (\thetaJ:3);
   \coordinate (Pcone) at (45:3);
 }
 \def\meridianPoints#1{%
   \filldraw[fill=leafgreen,draw=white,line width=.55pt]
    (Pj) circle[radius=#1];
   \filldraw[fill=black,draw=white,line width=.55pt]
    (Pcone) circle[radius=#1];
 }

 \begin{scope}
  \meridianCurves
  \draw[->] (0,0)--(3.6,0) node[right] {$|x|$};
  \draw[->] (0,0)--(0,3.58) node[above] {$|y|$};
  \node[below left] at (0,0) {$0$};
  \node[below] at (3,0) {$1$};
  \node[left] at (0,3) {$1$};
  \draw[leafgreen,thin] (0,0)--(Pj);
  \draw[leafgreen] (.83,0) arc (0:\thetaJ:.83);
  \node[leafgreen] at (24:1.08) {$\theta_j$};
  \node[leafblue] at (1,3.13) {$\partial B_1$};
  \node at (3.39,3.05) {$C$};
  \draw[leafgreen,thin] (.74,1.92)--(.64,{sqrt(.64*.64+\offsetJ)});
  \node[leafgreen] at (.83,2.13) {$\partial(R_j^{-1}G)$};
  \draw[gray!75,thin] (1.46,1.6) rectangle (2.60,2.74);
  \meridianPoints{1.55pt}
  \node at (1.73,-.67) {(a) The circular arc};
 \end{scope}

 \begin{scope}[shift={(4.85,0)}]
  \begin{scope}
   \clip (0,0) rectangle (3.42,3.42);
   \begin{scope}[scale=3]
    \begin{scope}[shift={(-1.46,-1.6)}]
     \meridianCurves
    \end{scope}
   \end{scope}
  \end{scope}
  \draw[gray!75,thin] (0,0) rectangle (3.42,3.42);
  \draw[thin] (Pcone) ++(45:.21)--++(-45:.21)--++(-135:.21);
  \draw[leafgreen,thin] (Pj)--(1.19,2.79);
  \node[leafgreen] at (1.12,3.01) {$\theta=\theta_j$};
  \draw[thin] (Pcone)--(2.05,.83);
  \node at (2.05,.59) {$\theta=\pi/4$};
  \node at (3.08,2.32) {$C$};
  \node[leafblue] at (3.03,.93) {$\partial B_1$};
  \meridianPoints{2pt}
  \node at (1.71,-.67) {(b) Near $\theta=\pi/4$};
 \end{scope}
\end{tikzpicture}
\caption{}
\label{fig:meridian}
\end{figure}

By the foliation in Section~\ref{sec:leaves}, there
is a unique leaf $\Sigma_{s_j}$ containing this orbit.
For $s\ne0$, the squared distance from the origin
along $\Sigma_s$ is given by $|X|^2=s^2\big(t^2+\sigma_\pm(t)^2\big),$ which is strictly increasing in $t>0$.
Thus each leaf meets any sphere centred at the origin
in at most one orbit. Hence $ \partial E_{s_j}\cap\partial B_{R_j}
 =\partial G\cap\partial B_{R_j}.$ 

We next show that $Z$ in \eqref{p:calibration} also calibrates $G$.
Since the traces agree, replacing $G$ by $E_{s_j}$ in $B_{R_j}$
adds no perimeter on $\partial B_{R_j}$.
By minimality and \eqref{p:calibration},
\begin{align*}
 A_{\bar\Psi}(G;B_{R_j})
 &\leq A_{\bar\Psi}(E_{s_j};B_{R_j})\\
 &=\int_{\partial^*E_{s_j}\cap B_{R_j}}
 Z\cdot\vec\nu_{E_{s_j}}\dd\mathcal H^{n-1}\\
 &=\int_{\partial^*G\cap B_{R_j}}
 Z\cdot\vec\nu_G\dd\mathcal H^{n-1}\\
 &\leq A_{\bar\Psi}(G;B_{R_j}).
\end{align*}
The second equality follows from the Gauss--Green formula
after mollifying the divergence-free field $Z$.

Thus $Z$ calibrates $G$. Thus equality holds throughout, and
\[
 \int_{\partial^*G\cap B_{R_j}}
 \underbrace{\big(\bar\Psi(\vec\nu_G)-Z\cdot\vec\nu_G\big)}_{\geq0}
 \dd\mathcal H^{n-1}=0.
\]
Since $R_j\to\infty$, $Z$ calibrates $G$.
By strict convexity, $\vec\nu_G=\vec\nu$ a.e. on $\partial^*G$,
and hence everywhere on $\partial G$ away from the axes
by \textup{(\ref{p:singular})} and continuity.

In particular, $\partial G$ is tangent to every leaf
it meets away from the axes.
At any such point $(x,y)\in\partial G\cap\Sigma_s$,
the two profiles can be written locally as
$|y|=\sigma_G(|x|)$ and $|y|=\sigma_s(|x|)$.
Setting $t_0=|x|$, we have
\[
 \sigma_G(t_0)=\sigma_s(t_0)=|y|,
 \quad
 \sigma_G'(t_0)=\sigma_s'(t_0).
\]
Since both profiles solve the same regular second-order
Euler--Lagrange equation, they coincide locally by
ODE uniqueness.
Since $\partial G$ is closed and
$\Sigma_s\cap\{|x||y|>0\}$ is connected, it follows
that $\partial G$ contains every leaf it meets,
away from the axes.

As each leaf meets every sufficiently large sphere
centred at the origin, the single-orbit property of
$\partial G\cap\partial B_{R_j}$ implies that
$\partial G$ coincides with a single leaf $\Sigma_s$
away from the axes. Thus $G=E_s$.
\end{proof}

\subsection{Comparison at the singular axis}\label{p:axis-comparison}

In Section~\ref{sec:construction}, we will need to rule out
one-sided contact between a minimizing boundary and $C\times\R$.
At a regular point of the cylinder, this follows from the
strong maximum principle \textup{(\ref{p:maximum})}.
The difficulty arises when contact occurs only along the
singular axis $\{0\}\times\R$.

Our idea is to bend $C\times\R$ slightly in the $z$-direction
while keeping it fixed at the two ends of a slab.
Near the singular axis, the radial curvature terms
dominate the effect of bending in $z$.
The resulting anisotropic normal field has strictly
negative divergence, allowing us to obtain a strict
comparison by a calibration argument as in
Section~\ref{sec:leaves}.

\begin{proposition}\label{p:axis-rigidity}
Let $E\subset\R^{n+1}$ be an $O(k+1)\times O(l+1)$-invariant
$A_\Phi$-minimizer. Suppose that for almost every $z\in\R$,
$\chi_E(\cdot,z)$ is nonincreasing in $|x|$ and nondecreasing
in $|y|$. If $(0,z_0)\in\partial E$ and either
\[
 E_+\times\R\subset E
 \quad\text{or}\quad
 E_-\times\R\subset E^c,
\]
then $E=E_+\times\R$.
\end{proposition}

\begin{proof}
By translation in $z$, we may assume $z_0=0$.
It suffices to consider the case $E_+\times\R\subset E$.
Indeed, $E^c$ also minimizes $A_\Phi$ since $\Phi$ is even. So in the second case we apply the same argument to $E^c$,
interchanging the two blocks in both the set and the integrand.

\smallskip
\noindent\underline{Step 1.}
Suppose $\partial E$ meets $(C\setminus\{0\})\times\R$.
By \textup{(\ref{p:singular})} and \textup{(\ref{p:maximum})},
the two boundaries coincide near each point of contact.
The contact set is therefore open and closed in the regular
part of the cylinder, which is connected. Thus
$(C\setminus\{0\})\times\R\subset\partial E$.
Since $E_+\times\R\subset E$, the side $|x|>|y|$ lies
locally outside $E$ along the regular part of the cylinder.
For almost every $z$, monotonicity in $|x|$ then gives
$\chi_E(\cdot,z)=0$ a.e. on $E_-$.
Thus $E=E_+\times\R$.

Suppose now that contact occurs only along the
singular axis, so that
$(C\setminus\{0\})\times\R\subset\operatorname{int}E$.
We will derive a contradiction by showing that
$0\in\operatorname{int}E$.

\smallskip
\noindent\underline{Step 2.}
At height $z$, we translate the profile $|x|=|y|$
by $s\cos z$ along the $|x|$-direction
(see Figure~\ref{fig:bent}). This gives
\[
 \mathcal M_s=\left\{|x|=|y|+s\cos z,\quad
 |z|<\pi/2\right\},\quad 0<s<1/2.
\]

\begin{figure}[htbp]
\centering
\begin{tikzpicture}[x=1.25cm,y=1.25cm,>=Stealth,font=\small]
 \begin{scope}
  \fill[leafblue!12]
   (0,0)--(0,2.54)--(3.81,2.54)--cycle;

  \fill[leafgreen!28]
   (.63,.42)--(1.16,.42)--(2.22,1.48)--cycle;

  \draw[->] (0,0)--(4.08,0) node[right] {$|x|$};
  \draw[->] (0,0)--(0,2.85) node[above] {$|y|$};

  \draw[densely dashed,gray]
   (0,2.34) node[left,black] {$r_0$}--(3.51,2.34);
  \draw[densely dashed,gray]
   (0,.42) node[left,black] {$\epsilon$}--(.63,.42);

  \draw[thick,densely dashed]
   (0,0)--(2.61,2.61) node[above left] {$C$};

  \draw[leafblue,thick]
   (0,0)--(3.81,2.54) node[above] {$\partial E$};

  \draw[leafgreen,thick]
   (1.16,.42)--(3.08,2.34);
  \draw[leafgreen,densely dashed]
   (.74,0)--(1.16,.42);

  \draw[orange!85!black,very thick]
   (.63,.42)--(1.16,.42);

  \node[leafblue] at (.65,1.62) {$E$};
  \node[leafgreen,rotate=45] at (2.77,1.64)
   {$\mathcal M_s$};

  \draw[leafgreen,->,thin]
   (1.94,.64)--(1.13,.64);
  \node[leafgreen,right] at (1.94,.64)
   {$F_\epsilon$};

  \node[below] at (.74,0) {$s$};
  \node at (1.8,-.74) {(a) At $z=0$};
 \end{scope}

 \begin{scope}[xshift=8.15cm]
  \draw[->] (-1.98,0)--(2.18,0) node[right] {$z$};
  \draw[->] (-1.77,0)--(-1.77,2.85)
   node[above] {$|x|-|y|$};
  \draw[densely dashed,gray] (0,0)--(0,2.13);

  \foreach \h in {.71,1.42,2.13}{
   \draw[leafgreen,thick,domain=-1.77:1.77,samples=80]
    plot (\x,{\h*cos(90*\x/1.77)});
  }

  \node[below] at (-1.77,0) {$-\pi/2$};
  \node[below] at (0,0) {$0$};
  \node[below] at (1.77,0) {$\pi/2$};
  \node[leafgreen] at (0,2.49)
   {$|x|-|y|=s\cos z$};
  \node at (0,-.74) {(b) At fixed $|y|$};
 \end{scope}
\end{tikzpicture}
\caption{The comparison hypersurfaces $\mathcal M_s$.
In (a), blue and green represent $E$ and $F_\varepsilon$, respectively, and orange denotes the cutoff boundary. Note that the profile of $E$ is schematic and need not correspond
to an actual minimizer.}
\label{fig:bent}
\end{figure}
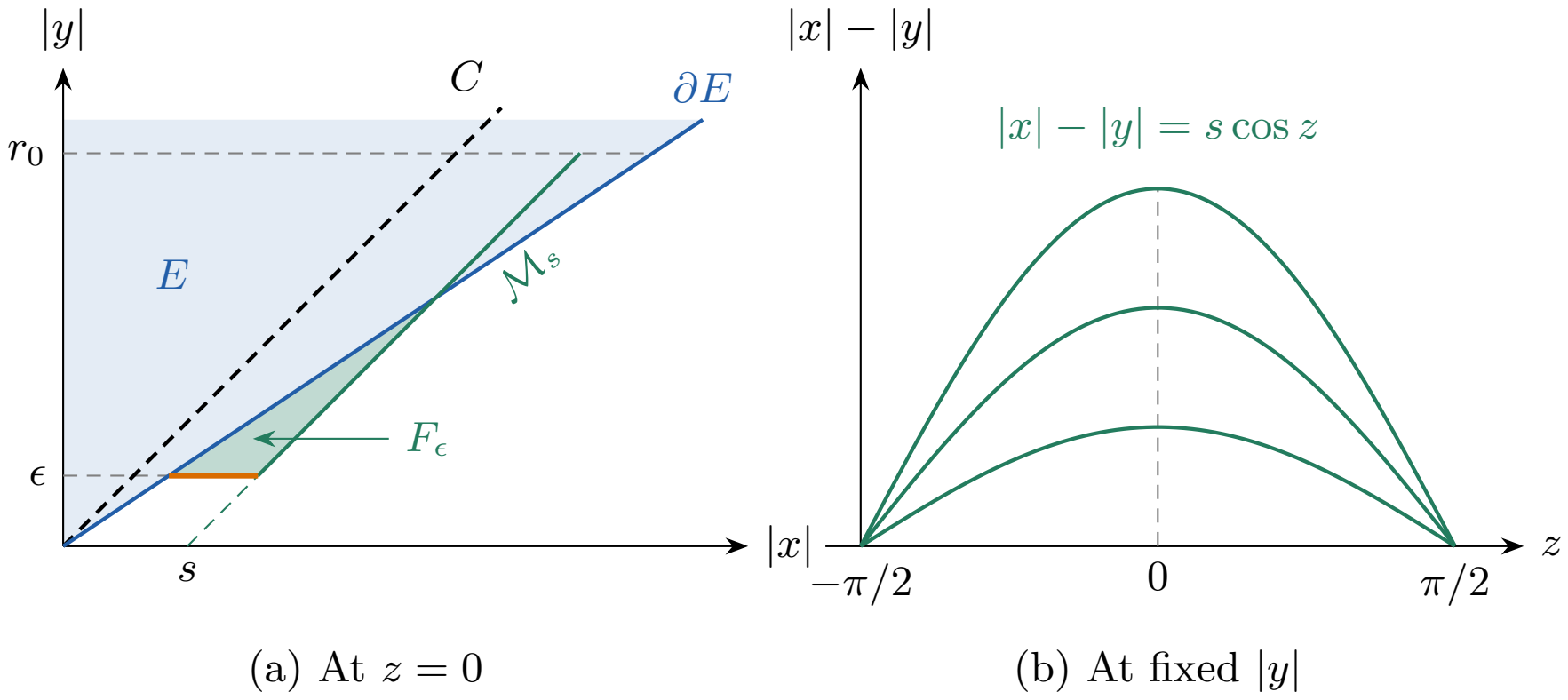

A normal vector to $\mathcal{M}_s$ pointing towards
increasing $|x|$ is given, away from $\{y=0\}$, by
\[
 \vec N_s=\left(\frac{x}{|x|},-\frac{y}{|y|},s\sin z\right).
\]
By \eqref{p:profile-normalization} and
\eqref{p:equatorial-extension}, the corresponding
anisotropic normal is
\[
 Y_s=D\Phi(\vec N_s)
 =\frac1{\sqrt{1+2Ks^2\sin^2z}}\left(
 \frac{l}{k+l}\frac{x}{|x|},
 -\frac{k}{k+l}\frac{y}{|y|},2Ks\sin z\right).
\]

Set $W_s:=\sqrt{1+2Ks^2\sin^2 z}=\Phi(\vec N_s)$.
By the one-homogeneity of $\Phi$, we have
$D^2\Phi(\vec N_s)\vec N_s=0$. Thus, using
$|x|-|y|=s\cos z$ on $\mathcal M_s$, we compute the anisotropic mean curvature of $\mathcal{M}_s$
\begin{align*}
 H_\Phi[\mathcal M_s]
 &:=\operatorname{div}_{\mathcal M_s}Y_s
 =\operatorname{div}Y_s\\
 &=\frac{kl}{(k+l)W_s}
 \left(\frac1{|x|}-\frac1{|y|}\right)
 +\frac{2Ks\cos z}{W_s^3}\\
 &=\underbrace{-\frac{kl}{k+l}
 \frac{s\cos z}{|x||y|W_s}}_{\text{radial curvature}}
 +\underbrace{\frac{2Ks\cos z}{W_s^3}}_{\text{bending in }z}.
\end{align*}

For the comparison below, we extend the anisotropic normals of $\mathcal M_s$ to the region
swept out by this family. Since $\mathcal M_s$ are the
level sets of $\lambda$, where $\lambda:=({|x|-|y|})/{\cos z}$ and $Y:=Y_\lambda.$ On $\mathcal M_s$, we have $\nabla\lambda=\vec N_s/\cos z$
and $\vec N_s\cdot\partial_sY_s=0$ by the one-homogeneity
of $\Phi$. Hence
\[
 \operatorname{div}Y
 =\operatorname{div}Y_s
 +\partial_sY_s\cdot\nabla\lambda
 =H_\Phi[\mathcal M_s].
\]

Choose $0<r_0<1/2$ so that $4Kr_0^2<kl/(k+l)$.
On $\mathcal M_s$ with $0<s\leq r_0$ and $0<|y|<r_0$,
we have $|x|=|y|+s\cos z<2r_0$ and hence the radial curvature dominates the bending in $z$. Then we obtain
\[
 \operatorname{div}Y<0
 \quad\text{for }0<|y|<r_0,\quad |z|<\pi/2,\quad
 |y|<|x|\leq |y|+r_0\cos z.
\]

\smallskip
\noindent\underline{Step 3.}
For $0<s<r_0$, let
\[
 D_s:=\{|y|<r_0,\quad |z|<\pi/2,\quad
 |x|<|y|+s\cos z\}.
\]
Since $0\in\operatorname{int}(D_s)$, it suffices to show
that $|D_s\setminus E|=0$ for some $s>0$.

By Step~1, the compact set
$\{|x|\leq |y|=r_0,\ |z|\leq\pi/2\}$
lies in $\operatorname{int}E$.
Thus we may fix $0<s<r_0$ sufficiently small so that
\[
 \{|x|\leq r_0+s,\quad |y|=r_0,\quad
 |z|\leq\pi/2\}\subset\operatorname{int}E.
\]

To avoid the singularity at $y=0$, we set
\[
 U_\varepsilon:=E\cup(D_s\cap\{|y|>\varepsilon\}),
 \quad F_\varepsilon:=U_\varepsilon\setminus E
\]
for $0<\varepsilon<r_0$ (see Figure~\ref{fig:bent}).
By Step~1 and the choice of $s$,
\[
 F_\varepsilon\Subset
 \{0<|y|<r_0,\quad |z|<\pi/2,\quad
 |y|<|x|<|y|+r_0\cos z\},
\]
where $\operatorname{div}Y<0$ by Step~2.

We now compare the perimeters of $U_\varepsilon$ and $E$.
On $\partial^*U_\varepsilon\cap\partial^*F_\varepsilon
\cap\mathcal M_s$, we have
\[
 \Phi(\vec\nu_{U_\varepsilon})
 =Y\cdot\vec\nu_{U_\varepsilon}
 =Y\cdot\vec\nu_{F_\varepsilon},
\]
while on $\partial^*E\cap\partial^*F_\varepsilon$,
convexity gives
\[
 -\Phi(\vec\nu_E)
 \leq -Y\cdot\vec\nu_E
 =Y\cdot\vec\nu_{F_\varepsilon}.
\]
The remaining boundary lies on $\{|y|=\varepsilon\}$
and has $\mathcal H^n$-measure $O(\varepsilon^l)$.

Let $B$ be a ball containing $\overline{D_s}$.
By minimality and the Gauss--Green formula,
\begin{align*}
 0&\leq A_\Phi(U_\varepsilon;B)-A_\Phi(E;B)\\
 &\leq\int_{\partial^*F_\varepsilon}
 Y\cdot\vec\nu_{F_\varepsilon}\dd\mathcal H^n
 +C\varepsilon^l\\
 &=\int_{F_\varepsilon}\operatorname{div}Y
 \dd X\dd z+C\varepsilon^l.
\end{align*}
Letting $\varepsilon\downarrow0$, we obtain by
monotone convergence
\[
 \int_{D_s\setminus E}(-\operatorname{div}Y)
 \dd X\dd z=0.
\]
Since $\operatorname{div}Y<0$ a.e. on $D_s\setminus E$,
we conclude that $|D_s\setminus E|=0$,
contradicting \textup{(\ref{p:density})} at
$0\in\partial E$.
\end{proof}

\subsection{The equation over the cylinder}\label{p:cylindrical-equation}

In Section~\ref{sec:construction}, we construct an entire
graph asymptotic to $C\times\R$ by rescaling solutions
of Dirichlet problems whose gradients become unbounded.
Following Simon~\cite{Simon89}, it is natural to describe
the graph as a normal perturbation of $C\times\R$
wherever it is sufficiently close to the regular part
of the cylinder.
We derive the equation for the normal displacement $h$
and its linearization at $h=0$.

Let $S=C\cap\mathbb S^{n-1}$. For
$(\omega,\omega')\in\mathbb S^k\times\mathbb S^l$, set
\[
 e_r=\frac1{\sqrt2}(\omega,\omega',0),\quad
 e_h=\frac1{\sqrt2}(-\omega,\omega',0).
\]
A regular point of $C\times\R$ has the form $re_r+ze_z$,
with unit normal $e_h$ pointing into $E_+\times\R$.
Moving each such point a signed distance $h$ along $e_h$
gives a normal graph over the cylinder.
By rotational invariance, $h$ is constant on each orbit
$rS\times\{z\}$ and hence depends only on $r$ and $z$.
Thus the graph is parametrized by
\[
 re_r+h(r,z)e_h+ze_z
 =\left(
 \frac{r-h}{\sqrt2}\omega,
 \frac{r+h}{\sqrt2}\omega',z
 \right),\quad |h|<r.
\]
Writing $X=(x,y)$ as before, we have
\[
 r=\frac{|x|+|y|}{\sqrt2},\quad
 h=\frac{|y|-|x|}{\sqrt2},\quad
 |X|^2=r^2+h^2.
\]

The tangent vectors in the $r$-direction and $z$-direction are
$e_r+h_re_h$ and $e_z+h_ze_h$, respectively.
Since the orbit directions are orthogonal to
$e_r,e_h,e_z$, a normal to the graph is $\vec N=e_h-h_re_r-h_ze_z.$ At fixed $(r,z)$, the orbit is a product of spheres $\mathbb S^k\left(\frac{r-h}{\sqrt2}\right)
 \times
 \mathbb S^l\left(\frac{r+h}{\sqrt2}\right).$ Hence the area element is $\dd\mathcal H^n
 =2^{-\frac{k+l}{2}}(r-h)^k(r+h)^l
 |\vec N|\dd r\dd z\dd\omega\dd\omega'.$ Since $\Phi(\vec N/|\vec N|)|\vec N|=\Phi(\vec N)$, by rotational invariance
and integration over the orbits, the anisotropic area
is a positive constant multiple of
\[
 \int r^{k+l}F(h/r,h_r,h_z)\dd r\dd z,
\]
where
\begin{equation}\label{p:cylindrical-density}
 F(\zeta,p,q)
 :=\frac1{2\sqrt2 K}
 \underbrace{(1-\zeta)^k(1+\zeta)^l}
 _{\text{relative orbit area}}
 \underbrace{\Phi(e_h-pe_r-qe_z)}
 _{\text{anisotropic graph density}}.
\end{equation}
Here $\zeta=h/r$ is the relative normal displacement,
and $p=h_r$, $q=h_z$ are the radial and vertical slopes,
respectively. All of them are scale invariant.

Suppose that the graph is $A_\Phi$-stationary.
Taking the first variation with respect to $h$, we obtain
\[
 0=\int r^{k+l}\left(
 \frac{F_\zeta}{r}\eta+F_p\eta_r+F_q\eta_z
 \right)\dd r\dd z
\]
for every $\eta \in C^\infty_c$,
with all derivatives of $F$ evaluated at $(h/r,h_r,h_z)$.
Integrating by parts, we see that $h=h(r,z)$ satisfies the nonlinear equation
\begin{equation}\label{p:nonlinear-cylinder}
 \mathcal{M}(h):=\frac1{r^{k+l}}\partial_r(r^{k+l}F_p)
 +\partial_z F_q-\frac{F_\zeta}{r}=0.
\end{equation}

\smallskip
\noindent\textbf{Linearization.}
We now linearize \eqref{p:nonlinear-cylinder} at $h=0$.
In the following computation, $F$ and its derivatives
are evaluated at $(0,0,0)$.

By the choice of $\Phi$ in Section~\ref{sec:extension}
and the normalization in \eqref{p:cylindrical-density},
we have
\[
 F=\frac1{4K},\quad
 F_{pp}=F_{qq}=1,\quad
 F_q=F_{pq}=F_{\zeta q}=0,
\]
where the last three equalities follow from the evenness
of $\Phi$ in $z$.
Since $h=0$ corresponds to the stationary cylinder
$C\times\R$, evaluating \eqref{p:nonlinear-cylinder}
at $h=0$ gives $(k+l)F_p=F_\zeta=(l-k)F,$ where the last equality follows from
\eqref{p:cylindrical-density}.

Setting $h=\tau v$ in \eqref{p:nonlinear-cylinder}
and differentiating at $\tau=0$, we obtain
\[
 \frac1{r^{k+l}}\partial_r\left[
 r^{k+l}\left(v_r+F_{p\zeta}\frac vr\right)
 \right]
 +v_{zz}-F_{p\zeta}\frac{v_r}{r}
 -F_{\zeta\zeta}\frac v{r^2}=0.
\]
The two terms in $F_{p\zeta}v_r/r$ cancel.
By \eqref{p:cylindrical-density}, $F_{p\zeta}=(l-k)F_p$ and $F_{\zeta\zeta}=\big((l-k)^2-k-l\big)F.$ Thus the coefficient of $v/r^2$ is
\[
 \begin{aligned}
 (k+l-1)F_{p\zeta}-F_{\zeta\zeta}
 &=(k+l-1)(l-k)F_p-\big((l-k)^2-k-l\big)F\\
 &=\left(k+l-\frac{(l-k)^2}{k+l}\right)F\\
 &=\frac{kl}{(k+l)K}=\lambda.
 \end{aligned}
\]
Hence the linearized equation is
\begin{equation}\label{p:jacobi}
 Lv:=D\mathcal{M}(0)(v)=v_{rr}+\frac{k+l}{r}v_r
 +\frac{\lambda}{r^2}v + v_{zz}=0.
\end{equation}

\smallskip
\noindent\textbf{Simon's cylindrical estimate.}
Recall that the radial solutions of \eqref{p:jacobi}
independent of $z$ are spanned by $r^{-\mu}$ and
$r^{-\mu-\beta}$. By \eqref{p:leaf-asymptotics},
the leaves of the minimizing foliation approach $C$
at the slower rate $r^{-\mu}$.

Simon's estimate~\cite[Theorem~1]{Simon89} links the radial
and vertical behavior of the graph. Roughly speaking,
if the horizontal sections approach $C$ slowly as
$r\to\infty$, they cannot accumulate too rapidly as
$z\to\infty$.

\begin{lemma}\label{c:simon}
Fix $0<\alpha<\varepsilon<\min\{1,\beta\}$ and $0<c_*<1$.
There exists $\delta\in(0,1)$ with the following property.

Let $\rho\colon\R\to(0,\infty)$ satisfy $\operatorname{Lip}\rho<\delta$ and $z\rho'(z)\geq0$ almost everywhere. (No need to be even.)

For $t>0$, set $\rho_*(t):=\max_{|z|\leq t}\rho(z)
 =\max\{\rho(t),\rho(-t)\}.$
 
Suppose that $h=h(r,z)$ solves \eqref{p:nonlinear-cylinder}
on $\{r>\rho(z)/2\}$ and satisfies $h_z>0$ and 
\begin{equation}\label{c:small-graph}
 \frac{|h|}{r}+|\nabla h|+r|\nabla^2h|\leq\delta,
\end{equation}
where the derivatives are taken on $C\times\R$.
For $r\geq\rho_*(t)$, denote the normal separation between the horizontal
sections at heights $\pm t$:
\[
 d(r,t):=h(r,t)-h(r,-t)
 =\int_{-t}^t h_z(r,z)\dd z
\]
Assume that for all sufficiently large $t$, the following
two conditions hold.
\begin{enumerate}
 \item[\textup{(1)}] \emph{Radial decay.}
 The separation decays no faster than $r^{-\mu-\alpha}$
 between the two radii $\rho_*(t)$ and
 $\delta^{-1}\rho_*(t)$,
 \begin{equation}\label{c:two-radii}
  d(\delta^{-1}\rho_*(t),t)
  \geq\delta^{\mu+\alpha}d(\rho_*(t),t).
 \end{equation}

 \item[\textup{(2)}] \emph{Noncollapse.}
 The separation $d(\rho_*(t),t)$ is nondecreasing
up to a fixed factor,
 \begin{equation}\label{c:noncollapse}
  d(\rho_*(s),s)\geq c_*d(\rho_*(t),t),
  \quad\text{for all }s\geq t.
 \end{equation}
\end{enumerate}
Then there exists $c>0$ such that
\begin{equation}\label{c:simon-bound}
 h_z(r,z)\geq cr^{-\mu}z^{-\varepsilon},
 \quad\text{for }z\geq r\geq\rho(z).
\end{equation}
\end{lemma}

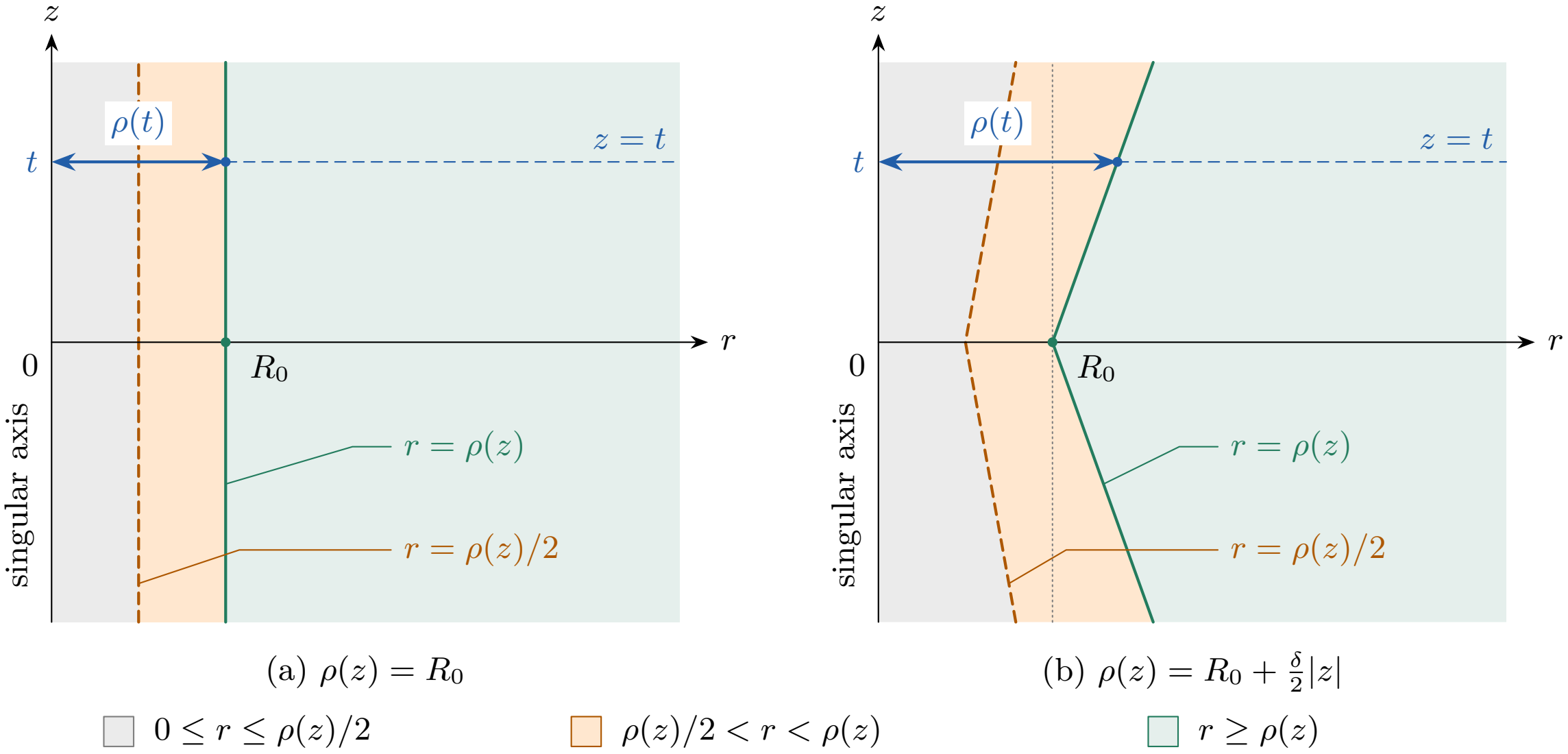
\begin{figure}[!htbp]
\centering
\begin{tikzpicture}[x=1.20cm,y=1.20cm,>=Stealth,font=\small,
                    line cap=round,line join=round]
 \foreach \rhoShift/\rhoSlope in {0/0,6.65/.36}{
  \begin{scope}[shift={(\rhoShift,0)}]
   \pgfmathsetmacro{\rhoOuter}{1.4+2.25*\rhoSlope}
   \pgfmathsetmacro{\rhoInner}{\rhoOuter/2}
   \pgfmathsetmacro{\rhoAtT}{1.4+1.45*\rhoSlope}
   \fill[gray!16]
    (0,-2.25)--(\rhoInner,-2.25)--(.7,0)--(\rhoInner,2.25)--(0,2.25)--cycle;
   \fill[orange!19]
    (\rhoInner,-2.25)--(.7,0)--(\rhoInner,2.25)--
    (\rhoOuter,2.25)--(1.4,0)--(\rhoOuter,-2.25)--cycle;
   \fill[leafgreen!12]
    (\rhoOuter,-2.25)--(1.4,0)--(\rhoOuter,2.25)--(5.05,2.25)--(5.05,-2.25)--cycle;
   \ifdim\rhoSlope pt>0pt
    \draw[gray,densely dotted,thin] (1.4,-2.25)--(1.4,2.25);
   \fi
   \draw[orange!68!black,thick,densely dashed]
    (\rhoInner,-2.25)--(.7,0)--(\rhoInner,2.25);
   \draw[leafgreen,thick] (\rhoOuter,-2.25)--(1.4,0)--(\rhoOuter,2.25);

   \draw[->] (0,-2.25)--(0,2.48) node[above] {$z$};
   \draw[->] (0,0)--(5.28,0) node[right] {$r$};
   \node[below left] at (0,0) {$0$};
   \node[rotate=90] at (-.26,-1.23) {singular axis};
   \fill[leafgreen] (1.4,0) circle[radius=1.35pt];
   \node[below right] at (1.49,0) {$R_0$};
   \draw[leafblue,densely dashed,thin]
    (\rhoAtT,1.45)--(5.05,1.45) node[above left] {$z=t$};
   \draw[leafblue,<->,thick] (0,1.45) node[left] {$t$}--(\rhoAtT,1.45);
   \fill[leafblue] (\rhoAtT,1.45) circle[radius=1.35pt];
   \node[leafblue,fill=white,inner sep=1.5pt]
    at ({\rhoAtT/2},1.76) {$\rho(t)$};

   \draw[leafgreen,thin] ({1.4+1.14*\rhoSlope},-1.14)--(2.42,-.84)
    --(2.73,-.84) node[right] {$r=\rho(z)$};
   \draw[orange!68!black,thin] ({.7+.97*\rhoSlope},-1.94)--(1.51,-1.67)
    --(2.73,-1.67) node[right] {$r=\rho(z)/2$};
  \end{scope}
 }
 \node at (2.525,-2.65) {(a) $\rho(z)=R_0$};
 \node at (9.175,-2.65) {(b) $\rho(z)=R_0+\frac{\delta}{2}|z|$};

 \draw[gray,fill=gray!16] (.42,-3.25) rectangle ++(.24,.24);
 \node[right] at (.72,-3.13) {$0\leq r\leq\rho(z)/2$};
 \draw[orange!68!black,fill=orange!19] (4.18,-3.25) rectangle ++(.24,.24);
 \node[right] at (4.48,-3.13) {$\rho(z)/2<r<\rho(z)$};
 \draw[leafgreen,fill=leafgreen!12] (8.82,-3.25) rectangle ++(.24,.24);
 \node[right] at (9.12,-3.13) {$r\geq\rho(z)$};
\end{tikzpicture}
\caption{Two choices of the radial cutoff $\rho$ in Lemma~\ref{c:simon}.}
\label{fig:radial-cutoff}
\end{figure}

\begin{proof}
Since $h$ is rotationally invariant, we may add
$r^{-2}\Delta_S h$ to the left-hand side of
\eqref{p:nonlinear-cylinder}.
By \eqref{p:jacobi}, the resulting equation has
linearization
\[
 L+r^{-2}\Delta_S
 =\Delta_{C\times\R}+\frac{\lambda}{r^2}.
\]
Thus, in view of \eqref{eq:roots}, the structural
and spectral assumptions of \cite[Theorem~1]{Simon89}
are satisfied. The conclusion follows directly
from that theorem.
\end{proof}

\section{Construction of the entire graph}\label{sec:construction}

For the rest of the paper, we fix the extension $\Phi$
of $\bar\Psi$ constructed in Section~\ref{sec:extension}.

\subsection{The Dirichlet problem and normalization}
\label{c:dirichlet-problems}

We seek solutions that are nonincreasing in $|x|$ and
nondecreasing in $|y|$. Following Simon~\cite[Section~6]{Simon89},
we solve a sequence of Dirichlet problems in $B=B_1\subset\R^n$.
In our notation, Simon prescribed the boundary values $u_j=\pm j,\text{ on }\partial B\cap E_\pm.$

Indeed, by comparison and the strong maximum principle,
$-j<u_j<j$ in $B$. On the other hand, fixing
$1/\sqrt2<|y|<1$ and taking $|x|=\sqrt{1-|y|^2}$,
monotonicity in $|x|$ would give
\[
 j>u_j(0,y)\geq u_j(x,y)=j,
\]
a contradiction.

We therefore prescribe $u_j=jg$ on $\partial B$, where
\[
 g(x,y)=|y|^2-|x|^2
       =2|y|^2-1=1-2|x|^2.
\]
The advantage of this choice is that $g$ admits a convex
extension depending only on $y$ and a concave extension
depending only on $x$. These give the lower and upper
barriers needed for the reflection argument below.

\begin{lemma}\label{c:dirichlet}
For each positive integer $j$, there is a unique solution
$u_j\in C^\infty(B)\cap C(\overline B)$ of \eqref{eq:graph-eq}
with $u_j=jg$ on $\partial B$. Moreover, $u_j$ is
$O(k+1)\times O(l+1)$-invariant, nonincreasing in $|x|$
and nondecreasing in $|y|$, and
\begin{equation}\label{c:cone-selection}
 \liminf_{j\to\infty}\frac1j
 \max_{\overline B_r}|\nabla u_j|>0
 \quad\text{for every }0<r<1.
\end{equation}
\end{lemma}

\begin{proof}
\underline{Step 1.}
Recall from Lemma~2.1 that $|\Psi(p)-\bar\Psi(p)|\leq C$.
Since $\bar\Psi$ is one-homogeneous, $\Psi(p)\sim|p|$ as
$|p|\to\infty$. Hence the functional $\int_B\Psi(\nabla u)$
has only linear growth. Minimizing it directly does not give
$W^{1,2}$ control. Thus we take
\[
 \Psi_j(p):=
 \begin{cases}
  \Psi(p),&|p|\leq4j,\\
  \Psi(p)+(|p|-4j)^2,&|p|>4j.
 \end{cases}
\]
For each fixed $j\in\mathbb N_+$, the modified integrand has
quadratic growth,
\[
 c|p|^2-C_j\leq\Psi_j(p)\leq C_j(1+|p|^2),
\]
where $c$ and $C_j$ are positive constants. Note that $\Psi_j$
is strictly convex. Thus there exists a unique $u_j\in W^{1,2}(B)$
minimizing $\int_B\Psi_j(\nabla u)$ among functions in $W^{1,2}(B)$
with trace $jg$. In the distributional sense, $u_j$ satisfies
\[
 \operatorname{div}(D\Psi_j(\nabla u_j))=0.
\]

Next, we want to show that $|\nabla u_j|\leq4j$, that is,
$\Psi_j(\nabla u_j)=\Psi(\nabla u_j)$. For $u\in C^2(B)$, at points where
$|\nabla u|\ne4j$, we write
\begin{equation}\label{c:modified-operator}
 \begin{aligned}
 \mathcal M_j u
 &:=\operatorname{div}(D\Psi_j(\nabla u))\\
 &=\sum_{i=1}^n\partial_i\big((\Psi_j)_{p_i}(\nabla u)\big)\\
 &=\sum_{i,k=1}^n(\Psi_j)_{p_i p_k}(\nabla u)u_{ik}\\
 &=\operatorname{tr}\big(D^2\Psi_j(\nabla u)D^2u\big).
 \end{aligned}
\end{equation}

We introduce the following two natural barrier functions with
$L=H=jg$ on $\partial B$,
\[
 \begin{aligned}
 L(x,y)&=j(2|y|^2-1),\\
 H(x,y)&=j(1-2|x|^2).
 \end{aligned}
\]
It is easy to check that $|\nabla L|,|\nabla H|<4j$ in $B$,
$D^2L\geq0$ and $D^2H\leq0$. Together with the strict convexity
of $\Psi_j$, this gives $\mathcal M_j L\geq0$ and $\mathcal M_j H\leq0$.
Thus, by the comparison principle, $L(X)\leq u_j(X)\leq H(X)$.

Now take $X,Y\in B$. Then
\[
 \begin{aligned}
 u_j(Y)-u_j(X)
 &\leq H(Y)-L(X)\\
 &=H(Y)-H(X)+H(X)-L(X)\\
 &\leq4j|Y-X|+2j(1-|X|^2).
 \end{aligned}
\]
In particular, if $X\in\partial B$ and $Y\in\overline B$, then
\begin{equation}\label{c:boundary-lip}
 |u_j(Y)-u_j(X)|\leq4j|Y-X|.
\end{equation}
Since $\mathcal M_j$ in \eqref{c:modified-operator} is translation
invariant, applying the comparison principle again
gives \eqref{c:boundary-lip} for all $X,Y\in\overline B$.
Hence $|\nabla u_j|\leq4j$ almost everywhere.

So far, we have shown that $u_j$ solves
\begin{equation}\label{c:unmodified-equation}
 \operatorname{div}(D\Psi(\nabla u_j))=0\quad\text{in }B.
\end{equation}
By Lemma~2.1, $D^2\Psi(p)[e,e]\geq c(1+|p|^2)^{-3/2}|e|^2$.
Thus, for each $j\in\mathbb N_+$, \eqref{c:unmodified-equation}
is uniformly elliptic on the range of $\nabla u_j$, so
$u_j\in C^\infty(B)$. By $O(k+1)\times O(l+1)$ symmetry and
uniqueness, $u_j(x,y)=u_j(|x|,|y|)$.

Notice that translating $u_j$ in the $x$-directions leaves the
lower barrier $L(x,y)$ unchanged on $\partial B$. Hence, for
a coordinate direction $e_i$ in $\R^{k+1}_x$ and $h>0$, we have
$u_j(x+he_i,y)\leq u_j(x,y)$. Thus $\partial_{|x|}u_j\leq0$.
Similarly, $\partial_{|y|}u_j\geq0$.

\smallskip
\noindent\underline{Step 2.}
Set $v_j=u_j/j$. We have $|v_j|\leq1$, $|\nabla v_j|\leq4$ and
$v_j=g$ on $\partial B$. Thus, by Arzel\`a--Ascoli, after passing
to a subsequence, we obtain $v_j\to v$ uniformly on $\overline B$,
where $v\in\operatorname{Lip}(\overline B)$ and $v=g$ on $\partial B$.
Next, our goal is to show that
\begin{equation}\label{c:limit-oscillation}
 \operatorname{osc}_{B_r}v>0\quad\text{for every }0<r<1.
\end{equation}
Indeed, since $\max_{\overline B_r}|\nabla u_j|
\geq\frac{j}{2r}\operatorname{osc}_{B_r}v_j$, this will give,
for each fixed $r$, a uniform constant $c>0$ such that
\[
 \liminf_{j\to\infty}\frac1j\max_{\overline B_r}|\nabla u_j|
 \geq c>0.
\]

Recall the Mooney--Yang foliation $\{\Sigma_s\}_{s\in\R}$
from Section~\ref{sec:leaves}, with $\Sigma_0=C$.
For any $-1<t<1$, consider $\{g=t\}\subset\partial B$.
Since $|x|^2+|y|^2=1$ and $|y|^2-|x|^2=t$, we have
$|x|=\sqrt{(1-t)/2}$ and $|y|=\sqrt{(1+t)/2}$.
Hence each boundary level set is exactly one
$O(k+1)\times O(l+1)$-orbit. Note that there is a unique
leaf $\Sigma_{s(t)}$ satisfying
\[
 \Sigma_{s(t)}\cap\partial B=\{g=t\}.
\]
It is natural to claim that
\begin{equation}\label{c:limit-leaves}
 \{v=t\}\cap B=\Sigma_{s(t)}\cap B.
\end{equation}

To prove this claim, we need the two calibrations introduced at the ends of
Sections~\ref{sec:leaves} and~\ref{sec:extension}.
Consider $M_j:=\operatorname{graph}u_j\subset\R^{n+1}$, which we
just constructed in Step~1, and take its unit normal vector to be
\[
 N_j:=\frac{(-\nabla u_j,1)}{\sqrt{1+|\nabla u_j|^2}}.
\]
Recall that $\Psi(p)=\Phi(p,-1)$ and $\bar\Psi(p)=\Phi(p,0)$.
By the anisotropic minimal surface equation, since $D\Phi$ is
zero-homogeneous and odd, we have
\[
 \begin{aligned}
 0&=\operatorname{div}\big(D\Phi(N_j)\big)\\
  &=\operatorname{div}\big(-D\Phi(\nabla u_j,-1)\big)\\
  &=\operatorname{div}\big(-D\Psi(\nabla u_j),\Phi_z(-\nabla u_j,1)\big).
 \end{aligned}
\]
Thus $-P_j:=-D\Psi(\nabla u_j)$ is the horizontal part of the
graph calibration $D\Phi(N_j)$, and $\operatorname{div}P_j=0$.

The other calibration is induced by the Mooney--Yang minimizing
cylinders $\Sigma_s\times\R\subset\R^{n+1}$. As defined before,
$Z(X):=D\bar\Psi(\vec\nu(X))$, where $\vec\nu(X)=\nu_{E_s}(X)$
for $X\in\Sigma_s\setminus\{0\}$. Here $\operatorname{div}Z=0$
and $Z\cdot\vec\nu=\bar\Psi(\vec\nu)$. Note that $Z$ is a common
calibration of the $\Sigma_s$. Since $\Phi$ is even in $z$,
$D\Phi(\vec\nu,0)=(Z,0)$.

We want to identify the geometry of the limit of
$\Gamma_{j,t}:=\{v_j=t\}\cap B=\{u_j=jt\}\cap B$.
Since $v_j=g$ on $\partial B$, we have
$\overline{\Gamma}_{j,t}\cap\partial B
=\Sigma_{s(t)}\cap\partial B=\{g=t\}$.
Our first goal is to compare the normal directions of
$M_j=\operatorname{graph}u_j$ and the minimizing cylinders,
i.e., to see how close $N_j$ is to $(\vec\nu,0)$.
The uniform ellipticity of $\Phi$ gives
\[
 \Phi(\eta)-D\Phi(\xi)\cdot\eta\geq c|\eta-\xi|^2
 \quad\text{for all }\eta,\xi\in\mathbb S^n.
\]
Hence
\[
 \begin{aligned}
 |N_j-(\vec\nu,0)|^2
 &\leq C\big(\Phi(\vec\nu,0)-D\Phi(N_j)\cdot(\vec\nu,0)\big)\\
 &=C\big(\bar\Psi(\vec\nu)+P_j\cdot\vec\nu\big).
 \end{aligned}
\]
So we define our first term by
\[
 \mathcal A_j(t):=\int_{\Sigma_{s(t)}\cap B}
 \big(\bar\Psi(\vec\nu)+P_j\cdot\vec\nu\big)\dd\mathcal H^{n-1}.
\]

Our next goal is to prove the claim \eqref{c:limit-leaves},
i.e., to show that $\Gamma_{j,t}$ is close to $\Sigma_{s(t)}\cap B$.
That is, denoting the unit normal vector to $\Gamma_{j,t}$ at
regular points by $\vec n_j:=-\nabla v_j/|\nabla v_j|$, we expect
$\vec n_j$ to be close to $\vec\nu$. It is natural to estimate
the second term
\[
 \mathcal B_j(t):=\int_{\Gamma_{j,t}}
 \big(\bar\Psi(\vec n_j)-Z\cdot\vec n_j\big)\dd\mathcal H^{n-1},
\]
where
\[
 \bar\Psi(\vec n_j)-Z\cdot\vec n_j
 =\bar\Psi(\vec n_j)-D\bar\Psi(\vec\nu(X))\cdot\vec n_j
 \geq c|\vec n_j-\vec\nu|^2.
\]

Note that
\[
 \bar\Psi(\vec\nu)+P_j\cdot\vec\nu
 =\big(D\bar\Psi(\vec\nu)+P_j\big)\cdot\vec\nu
 =(Z+P_j)\cdot\vec\nu,
\]
where $\operatorname{div}(Z+P_j)=0$ and
$\operatorname{Tr}_{\partial B}\{v_j>t\}
=\operatorname{Tr}_{\partial B}E_{s(t)}=\{g>t\}$.
By Gauss--Green, we have for almost every $t$
\[
 \begin{aligned}
 \mathcal A_j(t)+\mathcal B_j(t)
 &=\int_{\Gamma_{j,t}}
 \big((Z+P_j)\cdot\vec n_j+
       (\bar\Psi(\vec n_j)-Z\cdot\vec n_j)\big)\dd\mathcal H^{n-1}\\
 &=\int_{\Gamma_{j,t}}
 \big(\bar\Psi(\vec n_j)+P_j\cdot\vec n_j\big)\dd\mathcal H^{n-1}.
 \end{aligned}
\]
Then, by the coarea formula,
\[
 \begin{aligned}
 \int_{-1}^1\big(\mathcal A_j(t)+\mathcal B_j(t)\big)\dd t
 &=\int_B\big(\bar\Psi(\vec n_j)+P_j\cdot\vec n_j\big)
   |\nabla v_j|\dd X\\
 &=\frac1j\int_B
 \big(\bar\Psi(\vec n_j)+D\Psi(\nabla u_j)\cdot\vec n_j\big)
 |\nabla u_j|\dd X.
 \end{aligned}
\]
By the convexity of $\Psi$, we have
$\Psi(0)\geq\Psi(p)-D\Psi(p)\cdot p$.
Since $\bar\Psi(p)\leq\Psi(p)$, we obtain
\[
 0\leq\bar\Psi(p)-D\Psi(p)\cdot p\leq\Psi(0).
\]

Hence
\[
 \int_{-1}^1\big(\mathcal A_j(t)+\mathcal B_j(t)\big)\dd t
 \leq\frac{|B|\Psi(0)}{j}=:\frac Cj.
\]

Finally, we complete the proof as follows. On the one hand,
we have
\[
 \int_{-1}^1\int_{\Sigma_{s(t)}\cap B}
 |N_j-(\vec\nu,0)|^2\dd\mathcal H^{n-1}\dd t
 \leq\frac Cj.
\]
In particular,
\[
 \int_{-1}^1\int_{\Sigma_{s(t)}\cap B}
 \frac1{1+|\nabla u_j|^2}\dd\mathcal H^{n-1}\dd t
 \leq\frac Cj.
\]
For fixed $0<r<1$, set
\[
 M_j(r):=\max_{\overline B_r}|\nabla u_j|.
\]
Then
\[
 \frac Cj\geq
 \int_{-1}^1\int_{\Sigma_{s(t)}\cap B_r}
 \frac1{1+|\nabla u_j|^2}\dd\mathcal H^{n-1}\dd t
 \geq\frac1{1+M_j(r)^2}
 \underbrace{\int_{-1}^1
 \mathcal H^{n-1}(\Sigma_{s(t)}\cap B_r)\dd t}_{=:c(r)>0}.
\]
Hence $M_j(r)\geq c(r)\sqrt j$ for all sufficiently large $j$,
which is enough for the blow-up.

On the other hand, we can give the full geometric picture of $v$,
i.e., prove our earlier claim. Letting $j\to\infty$, we obtain
\[
 0\leq\int_B\big(\bar\Psi(\nabla v)+Z\cdot\nabla v\big)\dd X
 \leq\liminf_{j\to\infty}\int_B
 \big(\bar\Psi(\nabla v_j)+Z\cdot\nabla v_j\big)\dd X\leq0.
\]
Hence $\bar\Psi(\nabla v)+Z\cdot\nabla v=0$ a.e. That is,
\[
 \begin{aligned}
 \bar\Psi(-\nabla v)&=\bar\Psi(\nabla v)
 &&\text{(since $\bar\Psi$ is even)}\\
 &=-Z\cdot\nabla v &&\text{(by the above equality)}\\
 &=D\bar\Psi(\vec\nu)\cdot(-\nabla v)
 &&\text{(by the definition of $Z$)}.
 \end{aligned}
\]
Then, wherever $\nabla v\ne0$,
\[
 \bar\Psi\left(-\frac{\nabla v}{|\nabla v|}\right)
 =D\bar\Psi(\vec\nu)\cdot
 \left(-\frac{\nabla v}{|\nabla v|}\right).
\]
By the equality case of the calibration inequality,
$\nabla v=-|\nabla v|\vec\nu$ a.e. in $B$.

Hence, for any tangent vector $\tau$ to $\Sigma_s$, we have
$\nabla v\cdot\tau=0$ wherever the above identity holds.
In local foliation coordinates, write $X=F(\xi,s)$, where
$F(\xi,s)\in\Sigma_s$. Note that
\[
 \partial_{\xi_i}(v\circ F)
 =\nabla v(F)\cdot\partial_{\xi_i}F
 =-|\nabla v(F)|\vec\nu(F)\cdot\partial_{\xi_i}F=0
 \quad\text{a.e.}
\]
By Fubini's theorem, continuity and the connectedness of
$\Sigma_s\cap B$, we have $v|_{\Sigma_s\cap B}\equiv c(s)$
for $0<|s|<1$. Recall that $v=g$ on $\partial B$ and
$\Sigma_{s(t)}\cap\partial B=\{g=t\}$, so that $c(s(t))=t$.
For $C\cap B$, let $s\to0$. Thus we have proved
\eqref{c:limit-leaves}. This gives a strong geometric description
of the limit $v$, since
\[
 v_j=\frac{u_j}{j}\longrightarrow v
 \quad\text{uniformly on }\overline B.
\]
Now \eqref{c:limit-oscillation} follows readily.
For fixed $0<r<1$, take $0<s<r$. Then $v|_{\Sigma_s\cap B}>0$
and $v|_{\Sigma_{-s}\cap B}<0$, hence
$\operatorname{osc}_{B_r}v>0$.
\end{proof}

By symmetry, $\nabla u_j(0)=0$. Recall that for $0<r<1$,
\[
 M_j(r):=\max_{\overline B_r}|\nabla u_j|
\]
is nondecreasing in $r$. We have $M_j(1/2)\to\infty$ as
$j\to\infty$. Thus there exists $j_0\gg1$ such that for
$j\geq j_0$, we have $M_j(0)=0<1<M_j(1/2)$.
By continuity of $M_j(r)$ in $r$, there exists $r_j$ such that
$M_j(r_j)=1$. If $r_j\not\to0^+$ as $j\to\infty$, then there
exists $\delta>0$ such that, along a subsequence,
$1=M_j(r_j)\geq M_j(\delta)\to+\infty$, a contradiction.
Hence $r_j\to0$.

Take
\begin{equation}\label{c:rescaled-functions}
 U_j(X):=\frac{u_j(r_jX)-u_j(0)}{r_j},
 \quad X\in B_{1/r_j}\subseteq\R^n.
\end{equation}
Then
\[
 U_j(0)=0,\quad \nabla U_j(0)=0,\quad
 \max_{\overline B_1}|\nabla U_j|=1.
\]

\medskip
\begin{remark}
For the blow-up, it suffices to show that $M_j(r)\to\infty$
as $j\to\infty$ for each fixed $0<r<1$.
The preceding lemma gives more. With our choice of boundary
data, $u_j/j$ converges uniformly to a function whose level
sets are precisely the leaves of the Mooney--Yang foliation
in $B$.
\end{remark}

\medskip
\subsection{Exclusion of walls}\label{c:wall-exclusion}
\leavevmode\par\nobreak
\smallskip
\begin{definition}
    Let $\mathcal G$ denote the class of all sets $E\subseteq\R^{n+1}$
for which there exist $R_j\to+\infty$ and smooth solutions $V_j$
of \eqref{eq:graph-eq} in $B_{R_j}\subseteq\R^n$ satisfying
$V_j(x,y)=V_j(|x|,|y|)$ and
$\partial_{|x|}V_j\leq0$, $\partial_{|y|}V_j\geq0$, such that
\begin{equation}\label{c:normalized-limit}
 \{(X,z):z<V_j(X)\}\longrightarrow E
 \quad\text{in }L^1_{\mathrm{loc}}(\R^{n+1}).
\end{equation}
\end{definition}

\begin{remark}
    By the calibration in Section~\ref{sec:extension} and
\textup{(\ref{p:compactness})}, every $E\in\mathcal G$ minimizes
$A_\Phi$. Moreover, $\mathcal G$ is closed under vertical translations,
dilations and $L^1_{\mathrm{loc}}$ convergence. In particular,
\[
 r^{-1}(E-te_z)\in\mathcal G,\qquad r>0,\quad t\in\R.
\]
\end{remark}

\medskip
Fix a nontrivial $E\in\mathcal G$. By \eqref{c:normalized-limit},
$E$ inherits the symmetry and monotonicities of the approximating
subgraphs. More precisely, up to a null set,
$\chi_E(x,y,z)=\chi_E(|x|,|y|,z)$, and $\chi_E$ is nonincreasing
in $|x|$ and $z$ and nondecreasing in $|y|$.
In particular, almost every vertical fiber
$E_X:=\{z\in\R:(X,z)\in E\}$ is either $\varnothing$,
$(-\infty,U(X))$ or $\R$.

Thus, for some measurable $U\colon\R^n\to[-\infty,+\infty]$,
\[
 E=\{(X,z):z<U(X)\}.
\]
Set $I_+:=\{U=+\infty\}$ and $I_-:=\{U=-\infty\}$.
As $T\to+\infty$, we have
\begin{equation}\label{p:phase-limits}
 \begin{aligned}
 E-Te_z&=\{(X,z):z<U(X)-T\}\longrightarrow I_+\times\R,\\
 E+Te_z&=\{(X,z):z<U(X)+T\}\longrightarrow(\R^n\setminus I_-)\times\R
 \end{aligned}
 \qquad\text{in }L^1_{\mathrm{loc}}.
\end{equation}
Both cylinders belong to $\mathcal G$. Their bases inherit the
symmetry and radial monotonicities of $E$. Thus, by
Proposition~\ref{p:classification},
\[
 I_+=E_{s_+},\qquad \R^n\setminus I_-=E_{s_-},
\]
up to a null set, where we write $E_{+\infty}=\varnothing$ and
$E_{-\infty}=\R^n$.

Next, we call each nonempty $\partial I_\pm$ a \emph{wall}.
In particular, $\partial I_\pm=\Sigma_{s_\pm}$ whenever
$s_\pm\in\R$.

Since
\[
 E_{s_+}\times\R\subseteq E\subseteq E_{s_-}\times\R
\]
and the sets $E_s$ are strictly decreasing in $s$, we have
\[
 -\infty\leq s_-\leq s_+\leq+\infty.
\]

Suppose that $s_-<s_+$. Define the \emph{finite-height region} by
\[
 \Omega:=\R^n\setminus(\overline{I_+}\cup\overline{I_-})
 =E_{s_-}\setminus\overline{E_{s_+}}.
\]

\begin{figure}[!htbp]
\centering
\begin{tikzpicture}[x=1.19cm,y=1.19cm,>=Stealth,font=\small,
                    line cap=round,line join=round]
 \pgfmathsetmacro{\wallEnd}{sqrt(3.4^2-1.4^2)}
 \def\upperWall{plot[domain=0:\wallEnd,samples=75]
                    (\x,{sqrt(\x*\x+1.4^2)})}
 \def\lowerWall{plot[domain=0:\wallEnd,samples=75]
                    ({sqrt(\x*\x+1.4^2)},\x)}
 \begin{scope}
  \clip \upperWall --(3.4,3.4)
      --plot[domain=\wallEnd:0,samples=75] ({sqrt(\x*\x+1.4^2)},\x)
      --(0,0)--cycle;
  \fill[leafgreen!9] (0,0) rectangle (3.4,3.4);
  \foreach \u in {.4,.8,...,6.6}
   \draw[leafgreen!45,thin] (0,\u)--(\u,0);
 \end{scope}
 \draw[->] (0,0)--(3.85,0) node[right] {$|x|$};
 \draw[->] (0,0)--(0,3.85) node[above] {$|y|$};
 \node[below left] at (0,0) {$0$};
 \draw[thick,densely dashed] (0,0)--(3.55,3.55) node[right] {$C$};
 \draw[leafgreen,thick] \upperWall;
 \draw[leafgreen,thick] \lowerWall;
 \foreach \p in {(0,1.4),(1.4,0)}
   \fill[leafgreen] \p circle[radius=1.45pt];
 \node at (.55,2.3) {$I_+$};
 \node at (2.3,.55) {$I_-$};
 \node[fill=leafgreen!9,inner sep=1.5pt] at (1.13,1.13) {$\Omega$};
 \draw[leafgreen,thin] (1.94,{sqrt(1.94^2+1.4^2)})--(1.48,3.02)
     node[above] {$\partial I_+$};
 \draw[leafgreen,thin] ({sqrt(1.94^2+1.4^2)},1.94)--(3.02,1.48)
     node[right] {$\partial I_-$};
\end{tikzpicture}
\caption{The finite-height region $\Omega$ for $s_-<0<s_+$.}
\label{fig:finite-height}
\end{figure}
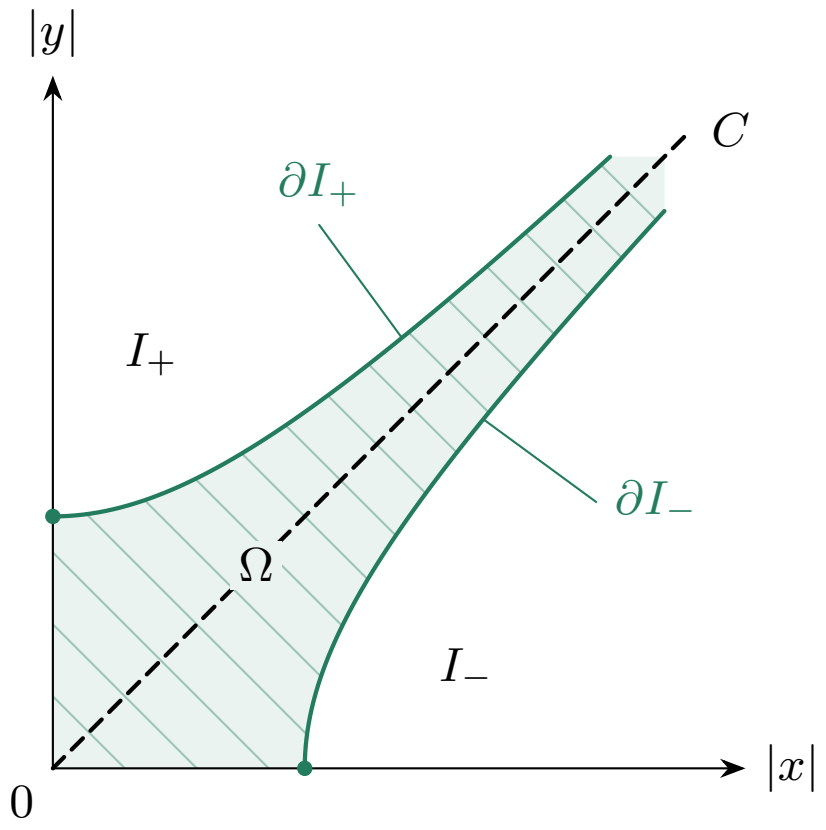

By \eqref{p:phase-limits} and \textup{(\ref{p:compactness})}, the
approximating solutions $V_j$ are locally uniformly bounded in
$\Omega$. Thus, by \eqref{p:graph-density-estimates}, Simon's interior
gradient estimate~\cite[Section~5]{Simon76} and elliptic regularity,
$V_j\to U$ in $C^\infty_{\mathrm{loc}}(\Omega)$, and $U$ satisfies
\begin{equation}\label{p:finite-domain}
 \operatorname{div}(D\Psi(DU))=0\quad\text{in }\Omega.
\end{equation}
The same convergence holds for subgraphs in $\mathcal G$ by
\textup{(\ref{p:compactness})}.

Moreover, $\partial E$ is the graph of $U$ over $\Omega$, and
\begin{equation}\label{p:no-finite-wall}
 \lim_{\substack{X\to P\\ X\in\Omega}}U(X)=\pm\infty
 \qquad(P\in\partial I_\pm).
\end{equation}
Indeed, any finite-height contact at a regular wall point $P$
would imply that $\{P\}\times\R\subseteq\partial E$ by
\textup{(\ref{p:maximum})}. Hence
\[
 (P,0)\in\partial(E-Te_z)\cap\partial(E+Te_z)
 \qquad\text{for all }T>0.
\]
Letting $T\to+\infty$ in \eqref{p:phase-limits} and using
\textup{(\ref{p:compactness})} gives
$P\in\partial I_+\cap\partial I_-$, contradicting $s_-<s_+$.
Contact at a singular wall point is excluded by
Proposition~\ref{p:axis-rigidity}.

\begin{proposition}\label{c:entire}
Every nontrivial $E\in\mathcal G$ is either a cylinder $E_s\times\R$
or the subgraph of a smooth entire solution of \eqref{eq:graph-eq}.
\end{proposition}

\begin{proof}
Recall that $E_{s_+}\times\R\subseteq E\subseteq E_{s_-}\times\R$.
If $s_-=s_+$, then $E=E_{s_+}\times\R$ is a cylinder.
If $s_-=-\infty$ and $s_+=+\infty$, then $\Omega=\R^n$,
and the conclusion follows from \eqref{p:finite-domain}.

It remains to exclude the cases of two walls and one wall.
Following Simon~\cite[Lemma~6.1]{Simon89}, we apply
Lemma~\ref{c:simon} to the normal graph of $\partial E$
over $C\times\R$.

\smallskip
\noindent\underline{Case 1. Two walls.}
Suppose that $-\infty<s_-<s_+<+\infty$.
Since $E_{s_+}\times\R\subsetneq E\subsetneq E_{s_-}\times\R$,
for every $z\in\R$ and $r>0$ we have
\[
 E_{s_+/r}\times\R\subseteq r^{-1}(E-ze_z)
 \subseteq E_{s_-/r}\times\R.
\]
Thus
\[
 r^{-1}(E-ze_z)\longrightarrow E_+\times\R
 \quad\text{in }L^1_{\mathrm{loc}}
\]
as $r\to\infty$, uniformly in $z$.

By \textup{(\ref{p:compactness})}, the convergence is smooth with
multiplicity one near $S\times\{0\}$. Hence, for sufficiently large
$r$, $\partial E$ is a normal graph over $C\times\R$ as in
Section~\ref{p:cylindrical-equation}, with
\begin{equation}\label{c:cone-limit}
 \frac{|h|}{r}+|\nabla h|+r|\nabla^2h|\longrightarrow0
 \qquad\text{uniformly in }z.
\end{equation}

\begin{figure}[!htbp]
\centering
\begin{tikzpicture}[scale=.90,transform shape,
                    x=1.10cm,y=1.10cm,>=Stealth,font=\small,
                    line cap=round,line join=round,
                    declare function={ngh(\u,\v)=tanh(2*\v)/(1+1.65*\u);}]
 \colorlet{graphorange}{orange!76!black}
 \def\ngT{.57}
 \pgfmathsetmacro{\ngH}{ngh(0,\ngT)}
 \def\ngPoints{%
  \filldraw[fill=leafblue,draw=white,line width=.5pt]
   (P) circle[radius=1.8pt];
  \filldraw[fill=graphorange,draw=white,line width=.5pt]
   (Q) circle[radius=1.8pt];
 }

 \begin{scope}
  \begin{scope}[shift={(2,0)},x={(5.28cm,-2cm)},
                y={(0cm,2.84cm)},z={(1.79cm,1.01cm)}]
   \def\ngRow#1{plot[domain=0:1,samples=21] (\x,{#1},{ngh(\x,#1)})}
   \def\ngCol#1#2{plot[domain=0:#2,samples=25] ({#1},\x,{ngh(#1,\x)})}

   \def\ngHalf#1{%
    \path[draw=graphorange,thick,fill=orange!24,fill opacity=.78]
     \ngCol{0}{#1}
     -- plot[domain=0:1,samples=21] (\x,{#1},{ngh(\x,#1)})
     -- plot[domain=#1:0,samples=25] (1,\x,{ngh(1,\x)});
    \foreach \u in {.125,.25,...,.875}{
     \draw[graphorange!60,very thin] \ngCol{\u}{#1};
    }
    \foreach \v in {.2,.4,.6,.8}{
     \draw[graphorange!60,very thin] \ngRow{#1*\v};
    }
   }
   \ngHalf{-1}
   \fill[leafblue!19,fill opacity=.70]
    (0,-1,0) -- (1,-1,0) --
    (1,1,0) -- (0,1,0) -- cycle;
   \foreach \u in {.125,.25,...,.875}{
    \draw[leafblue!44,very thin] (\u,-1,0) -- (\u,1,0);
   }
   \foreach \v in {-.8,-.6,...,.8}{
    \draw[leafblue!44,very thin] (0,\v,0) -- (1,\v,0);
   }
   \draw[leafblue,thick]
    (0,-1,0) -- (1,-1,0) --
    (1,1,0) -- (0,1,0) -- cycle;
   \ngHalf{1}
   \draw[leafblue,->] (0,-1,0) -- (0,1.20,0) node[above] {$z$};
   \draw[leafblue,->] (0,-1,0) -- (1.14,-1,0) node[right] {$r$};

   \coordinate (P) at (0,\ngT,0);
   \coordinate (Q) at (0,\ngT,{ngh(0,\ngT)});
   \draw[leafblue,densely dashed,thick] (P) -- (1,\ngT,0);
   \draw[graphorange,thick] \ngRow{\ngT};
   \foreach \u in {.333,.667,1}{
    \draw[leafgreen,thick,->] (\u,\ngT,0) -- (\u,\ngT,{ngh(\u,\ngT)});
   }
   \foreach \u in {0,.333,.667,1}{
    \draw[leafgreen,densely dashed,thin]
     (\u,-\ngT,0) -- (\u,-\ngT,{ngh(\u,-\ngT)});
   }
   \draw[leafgreen,thick,->,shorten >=1.5pt] (P) -- (Q)
    node[midway,sloped,above,fill=leafblue!12,inner sep=1.5pt] {$e_h$};
   \ngPoints
   \node[leafblue,left] at (P) {$P$};
   \node[graphorange,above right] at (Q) {$Q$};
   \coordinate (cyl) at (.06,.93,0);
   \coordinate (graph) at (.67,.91,{ngh(.67,.91)});
  \end{scope}
  \draw[leafblue,thin] (cyl) -- (1.48,2.86) -- (1.20,2.86)
   node[left] {$C\times\R$};
  \draw[graphorange,thin] (graph) -- (6.36,2.48)
   node[above] {$\partial E$};
  \draw[gray,thin,densely dashed] (1.92,1.42) -- (1.05,.75)
   node[left,black] {$z=t$};
  \node at (3.80,-5.37) {(a) $Q=P+h(r_0,t)e_h$};
 \end{scope}

 \begin{scope}[shift={(9,0)}]
  \draw[->] (0,0)--(3.95,0) node[right] {$|x|$};
  \draw[->] (0,0)--(0,3.73) node[above] {$|y|$};
  \node[below left] at (0,0) {$0$};
  \draw[leafblue,thick] (0,0)--(3.55,3.55) node[right] {$C$};
  \draw[graphorange,thick,domain=.65:1.77,samples=55]
   plot ({1.85*\x-.78*\ngH/\x},{1.85*\x+.78*\ngH/\x});
  \node[graphorange] at (1.33,3.36) {$\partial E\cap\{z=t\}$};
  \coordinate (P) at (1.85,1.85);
  \coordinate (Q) at ({1.85-.78*\ngH},{1.85+.78*\ngH});
  \draw[leafgreen,thin] (P) ++(45:.14)--++(135:.14)--++(225:.14);
  \draw[leafgreen,thick,->,shorten >=1.5pt] (P)--(Q);
  \node[leafgreen,rotate=-45] at (1.23,1.91) {$h(r_0,t)$};
  \ngPoints
  \node[leafblue,below right] at (P) {$P$};
  \node[graphorange,above left] at (Q) {$Q$};
  \node at (1.85,-.51) {(b) At $z=t$};
 \end{scope}

 \begin{scope}[shift={(10.85,-2.80)}]
  \pgfmathsetmacro{\ngX}{1.42*\ngH}
  \pgfmathsetmacro{\ngZ}{1.32*\ngT}
  \coordinate (P) at (0,\ngZ);
  \coordinate (Q) at (\ngX,\ngZ);
  \draw[->] (-2.13,0)--(2.14,0) node[right] {$h$};
  \draw[leafblue,->] (0,-1.50)--(0,1.55) node[above] {$z$};
  \foreach \s in {-1,1}{
   \draw[gray,densely dashed,thin] (-1.97,\s*\ngZ)--(0,\s*\ngZ);
   \draw[gray,densely dashed,thin] (\s*\ngX,\s*\ngZ)--(\s*\ngX,-1.73);
  }
  \node[left] at (-1.97,\ngZ) {$t$};
  \node[left] at (-1.97,-\ngZ) {$-t$};
  \draw[graphorange,thick,domain=-1.13:1.13,samples=65]
   plot ({1.42*ngh(0,\x)},{1.32*\x});
  \draw[leafgreen,thick,->,shorten >=1.5pt] (P)--(Q)
   node[midway,above] {$h(r_0,t)$};
  \draw[leafgreen,thick,->,shorten >=1.5pt]
   (0,-\ngZ)--(-\ngX,-\ngZ);
  \ngPoints
  \filldraw[fill=leafblue,draw=white,line width=.5pt]
   (0,-\ngZ) circle[radius=1.8pt];
  \filldraw[fill=graphorange,draw=white,line width=.5pt]
   (-\ngX,-\ngZ) circle[radius=1.8pt];
  \node[leafblue,above left] at (P) {$P$};
  \node[graphorange,right] at (Q) {$Q$};
  \node[graphorange] at (1.66,-.55) {$h_z>0$};
  \draw[leafgreen,thick,<->] (-\ngX,-1.68)--(\ngX,-1.68)
   node[midway,below] {$d(r_0,t)$};
  \node at (0,-2.57) {(c) At $r=r_0$};
 \end{scope}
\end{tikzpicture}
\caption{}
\label{fig:normal-graph}
\end{figure}

Indeed, we consider the graph representation
\[
 U\left(\frac{r-h(r,z)}{\sqrt2},\frac{r+h(r,z)}{\sqrt2}\right)=z.
\]
Differentiating in $z$ gives
\[
 \frac{h_z}{\sqrt2}\big(-\partial_{|x|}U+\partial_{|y|}U\big)=1.
\]
Since $\partial_{|x|}U\leq0$ and $\partial_{|y|}U\geq0$,
we obtain $h_z>0$.

Fix $0<\alpha<\varepsilon<\min\{1,\beta\}$ and $c_*=1/4$,
and let $\delta$ be given by Lemma~\ref{c:simon}.
By \eqref{c:cone-limit}, we may take $\rho\equiv R_0$ for
$R_0$ sufficiently large so that \eqref{c:small-graph} holds.

Denote by $H_s(r)$ the signed normal displacement of $\Sigma_s$
over $C$. By \eqref{p:leaf-asymptotics},
\begin{equation}\label{c:leaf-displacement}
 H_s(r)=a(s)r^{-\mu}+o(r^{-\mu}),
\end{equation}
where $a(s)=2^{(\mu-1)/2}a_\pm s|s|^\mu$ for $\pm s>0$ and
$a(0)=0$. In particular, $a(s)$ is strictly increasing.
By \eqref{p:phase-limits} and \textup{(\ref{p:compactness})},
\[
 \lim_{t\to\infty}d(r,t)=H_{s_+}(r)-H_{s_-}(r).
\]
Thus
\[
 \lim_{R_0\to\infty}\lim_{t\to\infty}
 \frac{d(R_0/\delta,t)}{d(R_0,t)}
 =\delta^\mu>\delta^{\mu+\alpha}.
\]
Hence \eqref{c:two-radii} holds for $R_0$ sufficiently large.
Moreover, \eqref{c:noncollapse} follows immediately from $h_z>0$.

Applying Lemma~\ref{c:simon}, we obtain
\begin{equation}\label{c:fixed-radius}
 \begin{aligned}
 2\delta R_0&\geq h(R_0,T)-h(R_0,R_0)\\
 &\geq cR_0^{-\mu}\int_{R_0}^T z^{-\varepsilon}\dd z
 \longrightarrow\infty
 \end{aligned}
\end{equation}
as $T\to\infty$, a contradiction.

\medskip
\noindent\underline{Case 2. One wall.}
Suppose that $s_-=-\infty$ and $s_+=s\in\R$.

Thus $I_+=E_s$, $I_-=\varnothing$ and
$\Omega=\R^n\setminus\overline{E_s}$.
In contrast to Case~1, we now have, as $t\to+\infty$,
\[
 E-te_z\longrightarrow E_s\times\R,\qquad
 E+te_z\longrightarrow\R^{n+1}.
\]
To recover a nontrivial limiting leaf at the negative end,
we rescale at a point of the level set $\{U=-t\}$.

Fix $\xi=(\omega,0)$, where $|\omega|=1$. For $R>0$,
\begin{equation}\label{c:reference-ray}
 R\xi\in\Omega\quad\Longleftrightarrow\quad R>-s.
\end{equation}
Set $f(R):=-U(R\xi)$. By symmetry and radial monotonicity,
\begin{equation}\label{c:axial-slope}
 f'(R)=-\nabla U(R\xi)\cdot\xi=|\nabla U(R\xi)|.
\end{equation}

We claim that for any $\Gamma>0$, there exists
$\widetilde E\in\mathcal G$ with one upper wall such that
\begin{equation}\label{c:large-slope}
 |\tilde s|<1,\quad \tilde f(1)=0,\quad
 \tilde f'(R)\geq\Gamma\quad(R\geq1),
\end{equation}
where $\widetilde I_+=E_{\tilde s}$ and $\widetilde I_-=\varnothing$.

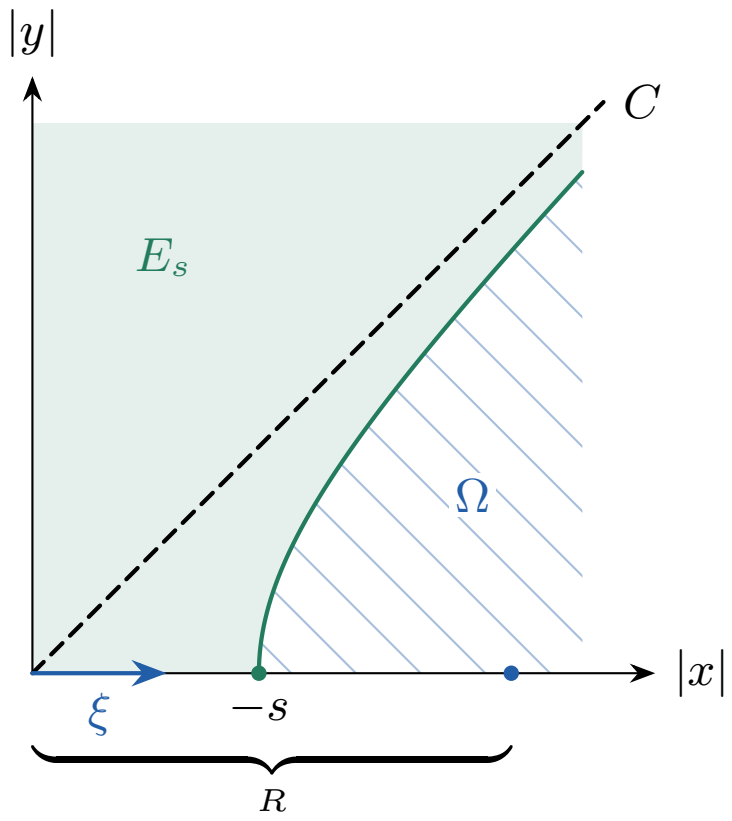
\begin{center}
\begin{tikzpicture}[x=1.07cm,y=1.07cm,>=Stealth,font=\small,
                    line cap=round,line join=round]
 \pgfmathsetmacro{\rayEnd}{sqrt(3.4^2-1.4^2)}
 \def\rayLeaf{plot[domain=0:\rayEnd,samples=75]
                   ({sqrt(\x*\x+1.4^2)},\x)}
 \fill[leafgreen!12] \rayLeaf --(3.4,3.4)--(0,3.4)--(0,0)--cycle;
 \begin{scope}
  \clip \rayLeaf --(3.4,0)--cycle;
  \foreach \u in {1.6,2,...,6.6}
   \draw[leafblue!40,thin] (0,\u)--(\u,0);
 \end{scope}
 \draw[->] (0,0)--(3.85,0) node[right] {$|x|$};
 \draw[->] (0,0)--(0,3.69) node[above] {$|y|$};
 \draw[thick,densely dashed] (0,0)--(3.53,3.53) node[right] {$C$};
 \draw[leafgreen,thick] \rayLeaf;
 \fill[leafgreen] (1.4,0) circle[radius=1.45pt];
 \node[below] at (1.4,0) {$-s$};
 \node[leafgreen] at (.81,2.57) {$E_s$};
 \node[leafblue,fill=white,inner sep=1pt] at (2.72,1.1) {$\Omega$};
 \draw[leafblue,thick,->] (0,0)--(.83,0) node[midway,below] {$\xi$};
 \fill[leafblue] (2.96,0) circle[radius=1.45pt];
 \node[inner sep=0pt] at (1.48,-.65)
    {$\underbrace{\hspace{3.1672cm}}_{R}$};
 \node at (1.48,-1.28) {(for $s<0$)};
\end{tikzpicture}
\end{center}

We first observe that $R^{-1}E\to E_+\times\R$ as $R\to\infty$.
Indeed, given any subsequential limit $F$, we have
$E_{s/R}\times\R\subseteq R^{-1}E$, whence $E_+\times\R\subseteq F$.
On the other hand, fixing any $P\in\partial E$, we have
$R^{-1}P\in\partial(R^{-1}E)$ and $R^{-1}P\to0$.
Hence $0\in\partial F$ by \textup{(\ref{p:compactness})},
and Proposition~\ref{p:axis-rigidity} gives $F=E_+\times\R$.

Since $\xi\in E_-$, for every $T>0$ and all sufficiently large $R$,
$(\xi,-T)\in\operatorname{int}((R^{-1}E)^c)$.
Thus $U(R\xi)/R<-T$, and hence
\[
 \frac{f(R)}R\longrightarrow+\infty
 \quad\text{and}\quad
 \limsup_{R\to+\infty}f'(R)=+\infty.
\]

Fix $R_0>2|s|$. Take $\Gamma$ sufficiently large that
$\Gamma>f'(R_0)$. Choose $t_j\to\infty$ such that
$f'(t_j)\to\infty$ and let
\[
 r_j:=\max\{r\in[R_0,t_j]:f'(r)=\Gamma\}.
\]
Then $f'(r_j)=\Gamma$ and $f'\geq\Gamma$ on $[r_j,t_j]$.
Passing to a subsequence, let
\[
 E_{s/r_j}\times\R\subseteq E_j
 :=\frac{E-U(r_j\xi)e_z}{r_j}
 \longrightarrow\widetilde E\in\mathcal G.
\]
Since $E_{1/2}\times\R\subseteq E_j$ and $(\xi,0)\in\partial E_j$,
by \textup{(\ref{p:compactness})} and \eqref{c:axial-slope} we have
\[
 \vec\nu_{\widetilde E}(\xi,0)\cdot e_z
 =\frac1{\sqrt{1+\Gamma^2}}>0.
\]
Case~1 implies that $\widetilde E$ has exactly one upper wall,
with parameter $-1<\tilde s\leq1/2$. Denoting the height of
$\widetilde E$ by $V$, we obtain from \eqref{p:finite-domain}
\[
 \frac{f(r_jR)-f(r_j)}{r_j}\longrightarrow -V(R\xi)
 \quad\text{in }C^\infty_{\mathrm{loc}}([1,\infty)).
\]
In particular, $t_j/r_j\to\infty$, since otherwise smooth convergence
would contradict $f'(t_j)\to\infty$. Thus
\[
 -\partial_R V(R\xi)=\lim_{j\to\infty}f'(r_jR)\geq\Gamma
 \qquad\text{for }R\geq1.
\]
This proves \eqref{c:large-slope}.

\smallskip
Next, for simplicity of notation, we write $E$ in place of
$\widetilde E$, and similarly for the other quantities.

We claim that there exists $M>0$, independent of $E$, such that
for any $(X_0,z)\in\partial E$ and
$r>(M/2)\max\{|s|,|X_0|\}$, $\partial E$ is a normal graph
near $rS\times\{z\}$ satisfying \eqref{c:small-graph}, that is,
\[
 \frac{|h|}{r}+|\nabla h|+r|\nabla^2h|\leq\delta.
\]

Indeed, otherwise there exist $E_j\in\mathcal G$ with upper walls
$\Sigma_{s_j}$, points $(X_j,z_j)\in\partial E_j$ and $r_j>0$
such that $(|s_j|+|X_j|)/r_j\to0$ and \eqref{c:small-graph} fails.
Passing to a subsequence, we have
\[
 F_j:=r_j^{-1}(E_j-z_je_z)\longrightarrow F\in\mathcal G.
\]
Since $E_{s_j/r_j}\times\R\subseteq F_j$ and
$(X_j/r_j,0)\in\partial F_j$, we obtain
$E_+\times\R\subseteq F$ and $(0,0)\in\partial F$.
Thus $F=E_+\times\R$ by Proposition~\ref{p:axis-rigidity}.

By \textup{(\ref{p:compactness})}, the convergence is smooth with
multiplicity one near $S\times\{0\}$, contradicting the failure
of \eqref{c:small-graph} after rescaling.

Recall from Case~1 that $H_{-1}$ denotes the signed normal displacement
of $\Sigma_{-1}$ over $C$. Since $H_{-1}(r)<0$ and
\[
 \lim_{r\to\infty}\frac{H_{-1}(r/\delta)}{H_{-1}(r)}
 =\delta^\mu>\delta^{\mu+\alpha},
\]
taking $M>0$ sufficiently large, we may assume that
\begin{equation}\label{c:negative-leaf}
 \frac{H_{-1}(M/\delta)}{H_{-1}(M)}>\delta^{\mu+\alpha}.
\end{equation}

Choose $E$ as in \eqref{c:large-slope} with $\Gamma>M/\delta$
to be fixed below. Since $f(1)=0$ and $f'(R)\geq\Gamma$ for
$R\geq1$, note that $f$ maps $[1,\infty)$ bijectively onto
$[0,\infty)$. In particular, for each $z<0$,
$U(f^{-1}(-z)\xi)=z$. Therefore, we set
\[
 \rho(z):=
 \begin{cases}
 M,&z\geq0,\\
 Mf^{-1}(-z),&z<0.
 \end{cases}
\]
In Figure~\ref{fig:wall}, $R_0=M$ and $R(t)=f^{-1}(t)$.

\begin{figure}[!htbp]
\centering
\begin{tikzpicture}[x=1.20cm,y=1.20cm,>=Stealth,font=\small,
                    line cap=round,line join=round]
 \def\wallcurve{(1.2,2.25)--(1.2,0)
   .. controls (1.56,-.75) and (1.8525,-1.5) .. (2.0775,-2.25)}
 \foreach \wallshift in {0,6.65}{
  \begin{scope}[shift={(\wallshift,0)}]
   \fill[leafgreen!12] (0,-2.25) rectangle (5.05,2.25);
   \fill[orange!19] \wallcurve --(0,-2.25)--(0,2.25)--cycle;
   \begin{scope}[xscale=.5]
    \fill[gray!16] \wallcurve --(0,-2.25)--(0,2.25)--cycle;
    \draw[orange!68!black,thick,densely dashed] \wallcurve;
   \end{scope}
   \draw[leafgreen,thick] \wallcurve;

   \draw[->] (0,-2.25)--(0,2.48) node[above] {$z$};
   \draw[->] (0,0)--(5.28,0) node[right] {$r$};
   \node[below left] at (0,0) {$0$};
   \fill[leafgreen] (1.2,0) circle[radius=1.35pt];
  \end{scope}
 }

 \foreach \wallheight in {1.5,-1.5}{
  \draw[gray,densely dashed,thin] (0,\wallheight)--(5.05,\wallheight);
 }
 \node[left] at (0,1.5) {$t$};
 \node[left] at (0,-1.5) {$-t$};
 \foreach \wallradius in {1.83,3.62}{
  \draw[leafblue,thick] (\wallradius,-1.5)--(\wallradius,1.5);
  \foreach \wallheight in {-1.5,1.5}{
   \filldraw[leafblue,draw=white,line width=.45pt]
    (\wallradius,\wallheight) circle[radius=1.85pt];
  }
 }
 \node[leafblue] at (1.83,1.86) {$\rho_*(t)$};
 \node[leafblue] at (3.62,1.86) {$\delta^{-1}\rho_*(t)$};
 \node at (2.525,-2.65) {(a) Comparing the levels $z=\pm t$};

 \begin{scope}[shift={(6.65,0)}]
  \draw[gray,densely dashed,thin] (0,1.2) node[left,black] {$R_0$}--(1.2,1.2);
  \draw[leafblue,very thick,->] (1.2,1.2)--(1.2,2.25);
  \filldraw[leafblue,draw=white,line width=.45pt]
   (1.2,1.2) circle[radius=1.85pt];
  \node[leafblue,right] at (1.34,1.74) {$r=R_0$};
  \node[below right] at (1.29,0) {$R_0$};

  \draw[leafgreen,thin] (1.64,-1)--(2.04,-.76)--(2.36,-.76)
   node[right] {$r=MR(-z)$};
  \draw[orange!68!black,thin] (.984,-1.9)--(1.44,-1.68)--(2.36,-1.68)
   node[right] {$r=\rho(z)/2$};
  \node at (2.525,-2.65) {(b) Integrating at $r=R_0$};
 \end{scope}
\end{tikzpicture}
\caption{The cutoff in the one-wall case.}
\label{fig:wall}
\end{figure}
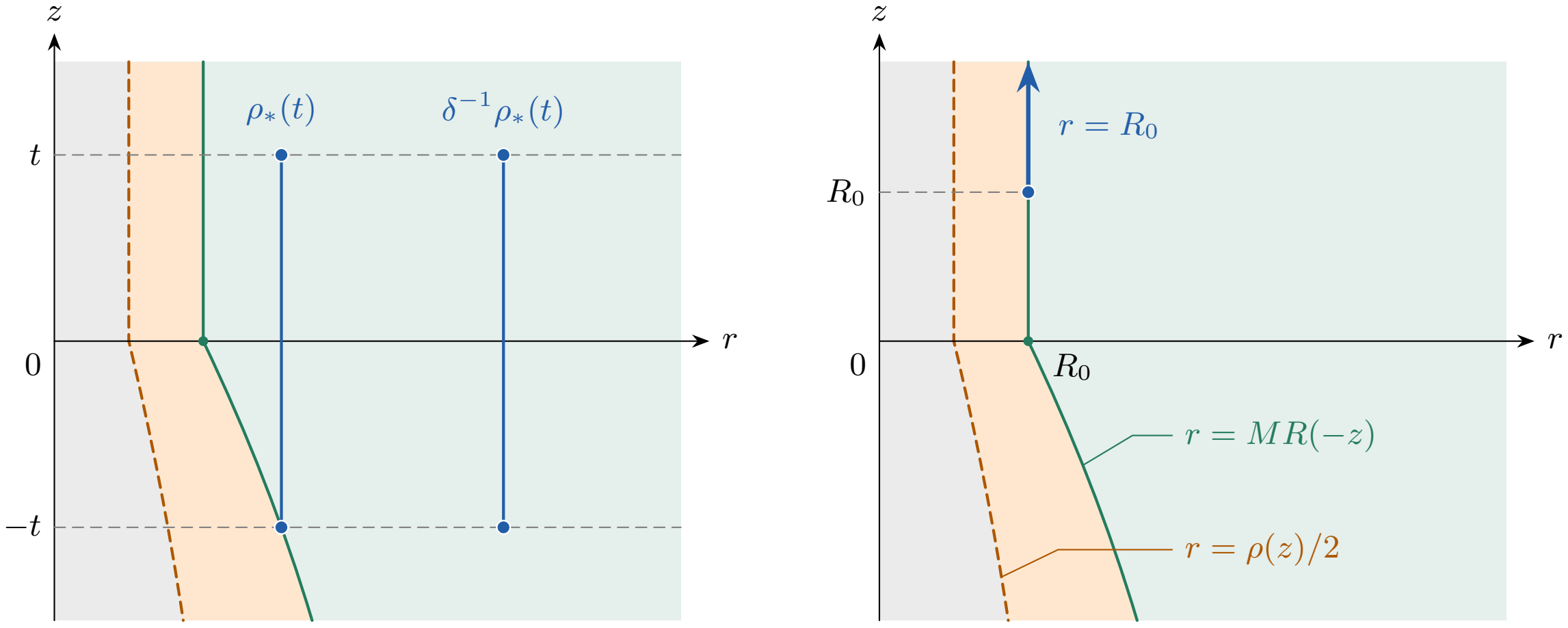

Since
\[
 \rho'(z)=-\frac{M}{f'(f^{-1}(-z))}
 \in[-M/\Gamma,0)\qquad\text{for }z<0,
\]
we have $\operatorname{Lip}\rho<\delta$ and $z\rho'(z)\geq0$
almost everywhere. By the choice of $M$, we obtain a normal
graph satisfying \eqref{c:small-graph} on $\{r>\rho(z)/2\}$.
Moreover, by stationarity, $h$ solves \eqref{p:nonlinear-cylinder},
and $U(re_r+h(r,z)e_h)=z$ implies that $h_z>0$.

It remains to verify \eqref{c:two-radii} and \eqref{c:noncollapse}.
By the same compactness arguments as above, as $R,\Gamma\to\infty$,
\[
 \frac{E-f(R)e_z}{R}\longrightarrow E_+\times\R
 \qquad\text{and}\qquad
 \frac{E+f(R)e_z}{R}\longrightarrow E_{-1}\times\R.
\]
Hence, by \textup{(\ref{p:compactness})}, for $\tau=M$ or $M/\delta$,
we have
\begin{equation}\label{c:two-levels}
 \frac{d(\tau R,f(R))}{R}\longrightarrow-H_{-1}(\tau).
\end{equation}
Thus, by \eqref{c:two-levels}, for sufficiently large $\Gamma$ and $R$,
\[
 \frac{d(MR/\delta,f(R))}{d(MR,f(R))}>\delta^{\mu+\alpha}
\]
and
\[
 \frac12|H_{-1}(M)|R\leq d(MR,f(R))\leq2|H_{-1}(M)|R.
\]
Since $\rho_*(f(R))=MR$ and $f$ is increasing,
\eqref{c:two-radii} and \eqref{c:noncollapse} follow.

Finally, Lemma~\ref{c:simon} gives
\[
 2\delta M\geq h(M,T)-h(M,M)
 \geq cM^{-\mu}\int_M^T z^{-\varepsilon}\dd z\longrightarrow\infty
\]
as $T\to\infty$, a contradiction.
\end{proof}

\medskip
\phantomsection\label{c:construction-proof}
\begin{proof}[Proof of Theorem~\ref{thm:construction}]
\leavevmode\par\nobreak
\noindent\underline{Step 1.}
Recall from \eqref{c:rescaled-functions} that for $X\in B_{1/r_j}$,
we have
\[
 U_j(X)=\frac{u_j(r_jX)-u_j(0)}{r_j},
\]
where $r_j\to0$ and $U_j(0)=0$, $\nabla U_j(0)=0$ and
$\max_{\overline B_1}|\nabla U_j|=1$.

Consider the subgraphs
$E_j:=\{(X,z):X\in B_{1/r_j},\ z<U_j(X)\}$.
By the calibration in Section~\ref{sec:extension}, each $E_j$
minimizes $A_\Phi$ in $B_{1/r_j}\times\R$.
Hence, by \textup{(\ref{p:compactness})}, passing to a subsequence,
$E_j\to E\in\mathcal G$ in $L^1_{\mathrm{loc}}(\R^{n+1})$.

Since $|U_j(X)|\leq1$ for $X\in B_1$, we have
\[
 B_1\times(-\infty,-1)\subseteq E_j,\qquad
 B_1\times(1,\infty)\subseteq E_j^c.
\]
Letting $j\to\infty$, we obtain
\[
 B_1\times(-\infty,-1)\subseteq E,\qquad
 B_1\times(1,\infty)\subseteq E^c.
\]
In particular, $E$ is nontrivial and cannot be a cylinder.

By Proposition~\ref{c:entire} and \eqref{p:finite-domain},
\[
 E=\{(X,z):z<u(X)\},\qquad U_j\longrightarrow u
 \quad\text{in }C^\infty_{\mathrm{loc}}(\R^n),
\]
where $u$ is a smooth entire solution of \eqref{eq:graph-eq}.

Note that $u(0)=0$, $\nabla u(0)=0$ and
$\max_{\overline B_1}|\nabla u|=1$. In particular, $u$ is nonaffine.
Moreover, the subgraph of $u$ belongs to $\mathcal G$.

\smallskip
\noindent\underline{Step 2.}
Let $R_j\to\infty$. By \textup{(\ref{p:compactness})} and the
closedness of $\mathcal G$, passing to a subsequence, we have
$R_j^{-1}E\to E_\infty\in\mathcal G$ in $L^1_{\mathrm{loc}}(\R^{n+1})$.
Since $u(0)=0$, $(0,0)\in\partial(R_j^{-1}E)$ implies that
$(0,0)\in\partial E_\infty$. We claim that $E_\infty$ is a cylinder.

Otherwise, applying Proposition~\ref{c:entire} and \eqref{p:finite-domain},
we obtain
$u_{R_j}(X):=\dfrac{u(R_jX)}{R_j}\to v(X)$ in $C^1_{\mathrm{loc}}(\R^n)$.
For each fixed $X\in\R^n$,
\[
 \nabla u(X)=\nabla u_{R_j}\left(\frac X{R_j}\right)
 \longrightarrow\nabla v(0).
\]
Hence $\nabla u$ is constant, contradicting the nonaffineness of $u$.

Thus $E_\infty=G\times\R$. Since $0\in\partial G$ and $G$ inherits
the symmetry and monotonicities of $E$, Proposition~\ref{p:classification}
gives $G=E_+$.
\end{proof}

\section{Sharp gradient growth}\label{sec:growth}

Let $u$ be the solution constructed in Theorem~\ref{thm:construction}.
Denote by
\[
 \vec\nu_z:=\vec\nu\cdot e_z=\frac{1}{\sqrt{1+|\nabla u|^2}}
\]
the vertical component of the upward unit normal to the graph of $u$.
Since the anisotropic area functional is invariant under vertical
translations, $\vec\nu_z$ is a positive Jacobi field on the graph of $u$.

On the other hand, wherever the graph of $u$ admits a normal graph
representation over $C\times\R$ as in Section~\ref{p:cylindrical-equation},
we have
\[
 u(re_r+h(r,z)e_h)=z.
\]
Differentiating with respect to $r$ and $z$, respectively, gives
\[
 \begin{cases}
  \nabla u\cdot(e_r+h_re_h)=0,\\
  h_z\nabla u\cdot e_h=1.
 \end{cases}
\]
Thus, by rotational invariance,
\begin{equation}\label{g:gradient-identity}
 \begin{cases}
  \displaystyle\nabla u=\frac{e_h-h_re_r}{h_z},\\ \noalign{\vskip 2pt}
  \displaystyle\vec\nu_z=\frac{h_z}{\sqrt{1+|\nabla h|^2}}.
 \end{cases}
\end{equation}
Here $h_z>0$ by the radial monotonicity of $u$.

Recall from \eqref{p:nonlinear-cylinder} and \eqref{p:jacobi} that
\[
 \mathcal M(h)=0
 \quad\text{and}\quad
 Lv:=D\mathcal M(0)[v]
 =v_{rr}+\frac{k+l}{r}v_r+\frac{\lambda}{r^2}v+v_{zz}.
\]
Differentiating \eqref{p:nonlinear-cylinder} with respect to $z$, we obtain
\[
 D\mathcal M(h)[h_z]=0.
\]
Moreover, by \eqref{eq:roots}, $L(r^{-\mu})=0$.
This motivates us to consider
\[
 W(r,z):=r^\mu h_z(r,z)>0.
\]
By direct computation,
\[
 \begin{aligned}
 r^\mu L(r^{-\mu}W)
 =W_{rr}+\frac{k+l-2\mu}{r}W_r+W_{zz}+\frac{\mu(\mu+1)-(k+l)\mu+\lambda}{r^2}W.
 \end{aligned}
\]
Since $\mu(\mu+1)-(k+l)\mu+\lambda=0$ and $k+l-2\mu=1+\beta$,
we obtain
\begin{equation}\label{g:W-equation}
 L_0W:=W_{rr}+\frac{1+\beta}{r}W_r+W_{zz}=\mathcal E,
\end{equation}
where $\mathcal E:=r^\mu\big(D\mathcal M(0)-D\mathcal M(h)\big)[h_z].$ On a sufficiently small normal graph, standard interior estimates give
\begin{equation}\label{g:W-interior}
 r|\nabla W|+r^2|\nabla^2W|\lesssim W
\end{equation}
and
\begin{equation}\label{g:coefficient-error}
 \frac{r^2|\mathcal E|}{W}
 \lesssim\frac{|h|}{r}+|\nabla h|+r|\nabla^2h|.
\end{equation}

To compare the values of $W$ at different radii along the same level
set of $u$, we fix $t\in\R$ and introduce polar coordinates centred
at $(0,t)$ by
\[
 \begin{cases}
 r=s\sin\theta,\\
 z=t+s\cos\theta,
 \end{cases}
 \quad 0<\theta<\pi.
\]
Since $\partial_r=\sin\theta\,\partial_s+\frac{\cos\theta}{s}\partial_\theta$ and $\partial_z=\cos\theta\,\partial_s-\frac{\sin\theta}{s}\partial_\theta$, we have
\[
 \begin{aligned}
 W_{rr}+W_{zz}=W_{ss}+\frac1sW_s+\frac1{s^2}W_{\theta\theta},\quad
 \frac{1+\beta}{r}W_r=\frac{1+\beta}{s}W_s+\frac{1+\beta}{s^2}\cot\theta\,W_\theta.
 \end{aligned}
\]
Thus \eqref{g:W-equation} becomes
\begin{equation}\label{g:polar}
 W_{ss}+\frac{\beta+2}{s}W_s
 +\frac{1}{s^2\sin^{1+\beta}\theta}
 \partial_\theta\big(\sin^{1+\beta}\theta\,W_\theta\big)=\mathcal E.
\end{equation}

We average $W$ over the semicircle
\[
 \Gamma_{s,t}:=\{(r,z):r^2+(z-t)^2=s^2,\ r>0\}.
\]
However, since the normal graph representation is available only
away from the singular axis, we exclude a tubular neighbourhood
of the axis of radius $\rho=\rho_t(s)$, to be chosen later
(see Figure~\ref{fig:sectors}(a)).

Let $\chi$ be a smooth nondecreasing function with $\chi=0$ on
$[0,1]$ and $\chi=1$ on $[2,\infty)$. We define
\begin{equation}\label{g:mean}
 M_t(s):=\int_0^\pi W(s\sin\theta,t+s\cos\theta)
 \chi\left(\frac{r}{\rho(s)}\right)\sin^{1+\beta}\theta\dd\theta,
\end{equation}
where $r=s\sin\theta$. For fixed $t$ we write $\rho(s)=\rho_t(s)$
and $\chi=\chi(r/\rho(s))$. We extend $\chi W$ by
zero near the endpoints.

Since $\chi$ vanishes near $\theta=0,\pi$, the angular term in
\eqref{g:polar} integrates to zero for $\chi W$. Thus
\begin{equation}\label{g:mean-ode}
 M_t''(s)+\frac{\beta+2}{s}M_t'(s)
 =\int_0^\pi L_0(\chi W)\sin^{1+\beta}\theta\dd\theta=:F_t(s).
\end{equation}
By \eqref{g:W-equation}, we have
\begin{equation}\label{g:mean-expansion}
 F_t(s)=\int_0^\pi\left(
 \chi\mathcal E+WL_0\chi+2\chi_sW_s
 +\frac{2}{s^2}\chi_\theta W_\theta\right)\sin^{1+\beta}\theta\dd\theta.
\end{equation}

We now establish the following proposition.

\begin{proposition}\label{g:mean-prop}
For $t\in\R$, set
\[
 \ell(t):=1+\operatorname{dist}(0,\{u=t\}).
\]
There exist constants $A>1$ and $\delta>0$ such that, for a suitable
choice of $\rho=\rho_t(s)$ in \eqref{g:mean}, we have
\begin{enumerate}[label=\textup{(\roman*)},leftmargin=2em,itemsep=3pt]
 \item $M_t(s)\sim W(s,t)$ and $s|M_t'(s)|\lesssim M_t(s)$.
 \item $\displaystyle s^2|F_t(s)|\lesssim
       \left(\frac{\ell(t)}s\right)^\delta M_t(s)$.
 \item If $s_1\geq s_2$, then $M_t(s_1)\lesssim M_t(s_2)$.
 \item $\displaystyle\lim_{s\to\infty}M_0(s)=a$ for some $a>0$.
\end{enumerate}
All the estimates are uniform in $t$.
\end{proposition}

Before proving Proposition~\ref{g:mean-prop}, we record the following three facts. Set $E=\{z<u\}$.

\smallskip
\noindent\textup{(i)} \emph{Translated blow-downs.}
Let $s_j\to\infty$ and $X_j/s_j\to\xi$. Applying the same
argument as in Step~2 of the proof of
Theorem~\ref{thm:construction} to the vertical translates
$E-u(X_j)e_z$, we obtain
\begin{equation}\label{g:translated-limits}
 \frac{E-u(X_j)e_z}{s_j}\longrightarrow E_\sigma\times\R
 \quad\text{in }L^1_{\mathrm{loc}},
\end{equation}
where $\Sigma_\sigma$ is the unique leaf through $\xi$.

\smallskip
\noindent\textup{(ii)} \emph{Harnack comparison.}
Since the convergence in \eqref{g:translated-limits} is smooth
on compact subsets of the connected regular part of the limiting
cylinder, the Harnack inequality for the positive Jacobi field
$\vec\nu_z$ gives
\begin{equation}\label{g:level-harnack}
 \vec\nu_z(X)\sim\vec\nu_z(Y)
 \quad\text{whenever }
 |X|\geq1,\, |X|\sim|Y|,\, |u(X)-u(Y)|\lesssim|X|.
\end{equation}

\smallskip
\noindent\textup{(iii)} \emph{Normal graph representation.}
For $r\geq A_0\ell(z)$, with $A_0$ sufficiently large,
$\partial E$ can be written as a normal graph $h(r,z)$ over
$C\times\R$ with
\begin{equation}\label{g:small-chart}
 \frac{|h|}{r}+|\nabla h|+r|\nabla^2h|\longrightarrow0
 \quad\text{as }r/\ell(z)\to\infty.
\end{equation}
Indeed, let $X_z$ be a nearest point of $\{u=z\}$ to the origin.
As $r/\ell(z)\to\infty$, we have $X_z/r\to0$. Since $C$ is
the only leaf through the origin, \eqref{g:translated-limits}
gives
\[
 r^{-1}(\partial E-ze_z)\longrightarrow C\times\R
 \quad\text{smoothly away from the singular axis}.
\]

\begin{proof}[Proof of Proposition~\ref{g:mean-prop}]
\leavevmode\par\nobreak
\noindent\underline{Proof of (i).}
We first compare $W(r,z)$ on $\Gamma_{s,t}$ with $W(s,t)$.
For $r\geq A_0\ell(z)$, set $P(r,z):=re_r+h(r,z)e_h$.
Recall that $u(P(r,z))=z$. By
\eqref{g:gradient-identity} and \eqref{g:small-chart},
\begin{equation}\label{g:W-normal}
 r\leq |P(r,z)|\leq\sqrt2r,\quad
 W(r,z)\sim r^\mu\vec\nu_z(P(r,z)).
\end{equation}
In particular, by \eqref{g:level-harnack},
\begin{equation}\label{g:vertical}
 W(s,z)\sim W(s,t)\quad\text{if }
 s\geq A_0\max\{\ell(z),\ell(t)\},\, |z-t|\leq2s.
\end{equation}
Since $|z-t|\leq s$ on $\Gamma_{s,t}$, it remains to compare
$W(r,z)$ with $W(s,z)$. The two points $P(r,z)$ and $P(s,z)$ lie
on the same level of $u$. However, near the ends of $\Gamma_{s,t}$
their distances from the origin need not be comparable.

Fix $0<\eta<\frac14\min\{\mu,\beta,1\}$. We claim that
\begin{equation}\label{g:angle-bound}
 |X|^{\mu+\eta}\vec\nu_z(X)\lesssim |Y|^{\mu+\eta}\vec\nu_z(Y)
 \quad\text{if } u(X)=u(Y)=t,\, 1\leq |X|\leq |Y|\leq2|t|.
\end{equation}
Suppose otherwise. Set $Q(X):=|X|^{\mu+\eta}\vec\nu_z(X)$ and
choose $X_j,Y_j$ on $\{u=t_j\}$ such that
\[
 1\leq |X_j|\leq |Y_j|=:s_j\leq2|t_j|,\quad
 Q(X_j)/Q(Y_j)\longrightarrow\infty.
\]
By \eqref{g:level-harnack}, $|X_j|/s_j\to0$. In particular, $s_j\to\infty$. Set
\[
 b_j(X):=1-4|u(X)-t_j|/s_j.
\]
For $1\leq |X|\leq s_j$ and $b_j(X)\geq0$, we have
\[
 Q(X)\lesssim (s_j/|X|)^m Q(Y_j)
\]
for some fixed $m>0$. Indeed, by radial monotonicity, once a level
meets $\partial B_R$, it meets every larger sphere about the origin.
Starting at $X$, we apply \eqref{g:level-harnack} on the same level
at successive dyadic radii up to $s_j$ and then compare with $Y_j$.

Let $P_j$ maximize $b_j^m Q$ on $\{1\leq |X|\leq s_j,\ b_j\geq0\}$. Since $b_j(X_j)=1$,
\[
 \frac{Q(X_j)}{Q(Y_j)}
 \leq b_j(P_j)^m\frac{Q(P_j)}{Q(Y_j)}
 \lesssim\left(\frac{s_j b_j(P_j)}{|P_j|}\right)^m.
\]
Hence $|P_j|=o(s_j b_j(P_j))$. Moreover, $|P_j|\to\infty$ since
$|u(P_j)|\geq |t_j|-s_j/4\geq s_j/4$.

Passing to a subsequence, let $P_j/|P_j|\to\xi$. By
\eqref{g:translated-limits},
\[
 \frac{\partial E-u(P_j)e_z}{|P_j|}
 \longrightarrow\Sigma_\sigma\times\R,\, \xi\in\Sigma_\sigma,
\]
smoothly away from the singular set. By Harnack's inequality and
interior estimates, the normalized fields $\vec\nu_z/\vec\nu_z(P_j)$
converge to a positive invariant Jacobi field $v$ on the regular
part of the cylinder, up to a subsequence.
On each compact subset of the rescaled graphs,
$b_j=b_j(P_j)+O(|P_j|/s_j)=(1+o(1))b_j(P_j)$. Thus the choice of $P_j$ gives \mbox{$v(X,z)\leq |X|^{-\mu-\eta}$ and $v(\xi,0)=1$}.

If $\sigma=0$, then $r^{-\mu-\eta}$ touches $v$ from above at
$(\xi,0)$. This contradicts $Lv=0$ since
\[
 L(r^{-\mu-\eta})=-\eta(\beta-\eta)r^{-\mu-\eta-2}<0.
\]
If $\sigma\ne0$, dilations of $\Sigma_\sigma$ give the positive
Jacobi field $|X\cdot\vec\nu|$. By $0\leq\sigma_\pm'<1$ and
\eqref{p:leaf-asymptotics},
\[
 |X\cdot\vec\nu|\geq\operatorname{dist}(X,C)\gtrsim |X|^{-\mu}
 \quad\text{as }|X|\to\infty.
\]
Hence
\[
 \frac{v(X,z)}{|X\cdot\vec\nu|}\longrightarrow0
 \quad\text{as }|X|\to\infty,
\]
uniformly in $z$. Let $(X_i,z_i)$ be a maximizing sequence for this
quotient. Then $X_i$ stays bounded. Passing to a subsequence,
$v(X,z+z_i)/|X\cdot\vec\nu|$ converges locally smoothly to a function
which attains its positive maximum and still tends to zero as
$|X|\to\infty$. This contradicts the strong maximum principle for
the quotient and proves \eqref{g:angle-bound}.

\begin{samepage}
We return to $\Gamma_{s,t}$. So far we have left $\rho=\rho_t(s)$
unspecified. For \textup{(i)} we only require that
\begin{equation}\label{g:rho-conditions}
 0<\rho\leq s/4,\, s|\rho'|+s^2|\rho''|\leq2\rho,\,
 r\geq A_0\ell(z)\quad\text{on }\Gamma_{s,t}\cap\{r\geq\rho\}.
\end{equation}
On this arc we have
\begin{equation}\label{g:W-derivatives}
 W(r,z)\lesssim(\sin\theta)^{-\eta}W(s,t),\quad
 W(r,z)\sim W(s,t)\quad\text{if }r\geq s/2.
\end{equation}
\end{samepage}
Indeed, for $r\geq s/2$ this follows from \eqref{g:level-harnack}.
For $r<s/2$, since either $t=0$ or $|t|\geq2s$, we have
$|z|\geq\sqrt3s/2$. Thus
\[
 |P(r,z)|\leq\sqrt2r<s\leq |P(s,z)|\leq\sqrt2s\leq2|z|.
\]
Applying \eqref{g:angle-bound} on $\{u=z\}$ and then \eqref{g:vertical},
we obtain
\[
 W(r,z)\lesssim (s/r)^\eta W(s,z)
 \lesssim (\sin\theta)^{-\eta}W(s,t).
\]

Since $\chi=1$ for $r\geq s/2$, we have $M_t(s)\gtrsim W(s,t)$.
On the other hand, $s|\chi_s|\lesssim1$ and
$s|W_s|\lesssim W/\sin\theta$ by \eqref{g:rho-conditions} and
\eqref{g:W-interior}. Differentiating \eqref{g:mean} and using
\eqref{g:W-derivatives}, we obtain
\[
 M_t(s)+s|M_t'(s)|\lesssim
 W(s,t)\int_0^\pi\sin^{\beta-\eta}\theta\dd\theta\lesssim W(s,t).
\]
This proves \textup{(i)}.

\smallskip
\begin{samepage}
\noindent\underline{Proof of (ii).}
By \eqref{g:mean-expansion}, we have
\begin{equation}\label{g:mean-error}
 \frac{s^2|F_t(s)|}{M_t(s)}
 \lesssim
 \underbrace{\sup_{\Gamma_{s,t}\cap\{r\geq\rho\}}
       \frac{r^2|\mathcal E|}{W}}_{\text{PDE error}}
 +\underbrace{\left(\frac{\rho}{s}\right)^{\beta-\eta}}_{\text{cutoff error}}.
\end{equation}
Indeed, by \textup{(i)} and \eqref{g:W-derivatives},
\[
 \frac{s^2}{r^2}\frac{W(r,z)}{M_t(s)}\sin^{1+\beta}\theta
 \lesssim\sin^{\beta-1-\eta}\theta.
\]
Since $\eta<\beta$, the right-hand side is integrable. This gives
the first term in \eqref{g:mean-error}. By \eqref{g:W-interior} and
\eqref{g:rho-conditions}, the terms involving derivatives of $\chi$
are $O(W/r^2)$ and are supported on $\rho\leq r\leq2\rho$.
Integrating the same weight over these two arcs gives the second term.
\end{samepage}

We next consider \eqref{g:mean-error} as $\rho/s\to0$.
The second term tends to zero. To control the first term near
the singular axis, we need a rate of convergence in
\eqref{g:small-chart}. We first obtain a preliminary bound for $h_z$.
We then use the equation for $h$ at each fixed height to bootstrap
this bound and obtain power decay of the error.

Take $\rho=\varepsilon s$ with $\varepsilon>0$ fixed.
We claim that for any $t\in\R$,
\begin{equation}\label{g:rough-transfer}
 h_z(s_1,t)\lesssim\left(\frac{s_2}{s_1}\right)^{\mu-\eta}h_z(s_2,t)
 \quad\text{for }s_1\geq s_2\geq A\ell(t).
\end{equation}

Let $s_1\geq s_2$ be in the range of \textup{(i)}.
Writing \eqref{g:mean-ode} as $(s^{\beta+2}M_t')'=s^{\beta+2}F_t$
and integrating twice, we obtain
\begin{equation}\label{g:integrated-mean}
 M_t(s_1)=M_t(s_2)+\frac{s_2M_t'(s_2)}{\beta+1}
 \left[1-\left(\frac{s_2}{s_1}\right)^{\beta+1}\right]
 +\frac1{\beta+1}\int_{s_2}^{s_1}
 \left[1-\left(\frac{\tau}{s_1}\right)^{\beta+1}\right]\tau F_t(\tau)\dd\tau.
\end{equation}
By \textup{(i)} and Gronwall's inequality,
\begin{equation}\label{g:mean-transfer}
 M_t(s_1)\lesssim M_t(s_2)\exp\left(
 \frac1{\beta+1}\int_{s_2}^{s_1}\frac{\tau^2|F_t(\tau)|}{M_t(\tau)}
 \frac{\dd\tau}{\tau}\right).
\end{equation}
Note that \eqref{g:integrated-mean} and \eqref{g:mean-transfer}
hold for any $\rho$ satisfying \eqref{g:rho-conditions}.
Since $M_t(s)\sim s^\mu h_z(s,t)$, to prove \eqref{g:rough-transfer}
it suffices to bound the exponential by $(s_1/s_2)^\eta$.

Choose $\varepsilon$ small to control the second term in
\eqref{g:mean-error}. For the first term we need to see how $\ell(z)$
varies along $\Gamma_{s,t}$.
Taking $s_j=|X_j|$ in \eqref{g:translated-limits} gives
$|\nabla u(X)|\to\infty$ as $|X|\to\infty$. Thus $u(0,y)\to+\infty$
and $u(x,0)\to-\infty$ along the two axes.
Choose a nearest point $X_t$ of $\{u=t\}$ on the corresponding axis.
Differentiating $\ell(t)=1+|X_t|$ gives, as $|t|\to\infty$,
\begin{equation}\label{g:marked-radii}
 |\ell'(t)|=\frac1{|\nabla u(X_t)|}\sim\vec\nu_z(X_t)\to0,
 \quad \ell(t)\to\infty,\, \ell(t)=o(|t|).
\end{equation}
It follows that $\sup_{|z-t|\leq s}\ell(z)/s\to0$ as $s/\ell(t)\to\infty$.
In particular, $r/\ell(z)\to\infty$ uniformly on the arc $r\geq\varepsilon s$.
Thus for $A$ sufficiently large, \eqref{g:small-chart},
\eqref{g:coefficient-error} and \eqref{g:mean-transfer} give
\[
 \frac{s^2|F_t(s)|}{M_t(s)}\leq(\beta+1)\eta,\quad
 M_t(s_1)\lesssim M_t(s_2)\exp\left(\eta\int_{s_2}^{s_1}\frac{\dd\tau}{\tau}\right)
 = (s_1/s_2)^\eta M_t(s_2).
\]
This proves \eqref{g:rough-transfer} for $t=0$ or $s_1\leq |t|/2$.
For $s_2\geq |t|/2$ it follows from
\eqref{g:vertical} and the estimate at height $z=0$.
If $s_2<|t|/2<s_1$, we split the interval at $|t|/2$.

Taking $t=0$ and $s_2=A$ in \eqref{g:rough-transfer} gives
$h_z(s_1,0)\lesssim s_1^{-\mu+\eta}$. For general $t$ we cannot fix
$s_2$ independently of $t$ since $s_2\geq A\ell(t)$.
For $|X|$ large, set $t=u(X)$ and $s_1=\max\{|X|,|t|\}$.
By \eqref{g:marked-radii}, $s_1\geq A\ell(t)$. Comparing $X$ with
$P(s_1,t)$ on $\{u=t\}$ gives
\begin{equation}\label{g:point-comparison}
 \vec\nu_z(X)\lesssim
 \left(\frac{s_1}{|X|}\right)^{\mu+\eta}h_z(s_1,t).
\end{equation}
Indeed, if $s_1=|X|$ we use \eqref{g:level-harnack}. If $s_1>|X|$,
then $|X|\leq |P(s_1,t)|\leq\sqrt2|t|$ and we use \eqref{g:angle-bound}.

If $s_1\leq |X|^2$, then $h_z(s_1,t)\sim h_z(s_1,0)$ by \eqref{g:vertical}.
Thus $\vec\nu_z(X)\lesssim |X|^{-\mu-\eta}s_1^{2\eta}\leq |X|^{-\mu+3\eta}$.

If $s_1=|t|>|X|^2$, we compare the separation of the levels $0$ and $t$
at the two radii $s_2=2A|X|$ and $s_1$. Since $u(0)=0$, every intermediate
level $\{u=z\}$ meets the segment $[0,X]$. Hence $\ell(z)\leq1+|X|$
and $A\ell(z)\leq s_2$. Integrating \eqref{g:rough-transfer} between
$0$ and $t$ and using \eqref{g:vertical} and $h_z>0$, we obtain
\[
 \begin{aligned}
 s_1 h_z(s_1,t)&\sim |h(s_1,t)-h(s_1,0)|\\
 &\lesssim (s_2/s_1)^{\mu-\eta}|h(s_2,t)-h(s_2,0)|
 \lesssim (|X|/s_1)^{\mu-\eta}|X|.
 \end{aligned}
\]
Thus \eqref{g:point-comparison} gives
$\vec\nu_z(X)\lesssim(|X|/s_1)^{1-2\eta}\leq |X|^{-1+2\eta}$.

In both cases $\vec\nu_z(X)\lesssim |X|^{-\eta}$ since $4\eta<\min\{1,\mu\}$.
Applying this at $P(r,z)$ and at $X_t$, respectively, and using
\eqref{g:W-interior} and \eqref{g:marked-radii}, we obtain
\begin{equation}\label{g:outer-v-bound}
 |h_z|+r|\nabla h_z|\lesssim r^{-\eta},\quad
 \ell(z)\lesssim\ell(t)+|z-t|^{1/(1+\eta)},
\end{equation}
where the second inequality follows by integrating
$\ell^\eta|\ell'|\lesssim1$ for large heights.

\begin{samepage}
We return to the equation for $h$. Fix $z$. By
\eqref{g:outer-v-bound}, all the terms involving $z$-derivatives
in $r\mathcal M(h)$ are $O(r^{-\eta})$. By symmetry the remaining
terms depend only on $h/r$, $h_r$ and $rh_{rr}$.
Since $F_{pp}(0)=1$, solving \eqref{p:nonlinear-cylinder} for $rh_{rr}$
and linearizing at $C$ as in \eqref{p:jacobi} gives
\begin{equation}\label{g:radial}
 rh_{rr}+(k+l)h_r+\lambda h/r
 =O\big((|h_r|+|h|/r)^2+r^{-\eta}\big).
\end{equation}
For $\gamma=\mu$ or $\mu+\beta$, by \eqref{eq:roots} the left-hand side equals
$(\partial_r+(k+l-1-\gamma)/r)(rh_r+\gamma h)$.
Since $k+l-1-\gamma\geq\mu$ in both cases, setting
$B:=|rh_r+\mu h|+|rh_r+(\mu+\beta)h|\sim r|h_r|+|h|$, we have almost everywhere
\[
 B'\leq-\mu B/r+C(B/r)^2+Cr^{-\eta}\leq Cr^{-\eta},
\]
since $B/r$ is small by \eqref{g:small-chart}.
Integrating from $r_0=A_0\ell(z)$ and using $B(r_0)\lesssim r_0$,
we obtain $B(r)\lesssim\ell(z)+r^{1-\eta}$. Thus, by
\eqref{g:radial}, \eqref{g:outer-v-bound} and \eqref{g:coefficient-error},
\begin{equation}\label{g:coefficient-rate}
 \frac{r^2|\mathcal E|}{W}
 \lesssim\frac{|h|}{r}+|\nabla h|+r|\nabla^2h|
 \lesssim\frac{\ell(z)}r+r^{-\eta}
 \lesssim\left(\frac{\ell(z)}r\right)^\eta.
\end{equation}
\end{samepage}

We now choose $\rho$ so that $\ell(z)/\rho\lesssim\rho/s$
on $\Gamma_{s,t}$. Then by \eqref{g:coefficient-rate} the first term
in \eqref{g:mean-error} is also bounded by a power of $\rho/s$. Take
\begin{equation}\label{g:rho-choice}
 \rho=s\left(\frac{\ell(t)}s\right)^{\eta/4}.
\end{equation}
Since $|z-t|\leq s$ on $\Gamma_{s,t}$, \eqref{g:outer-v-bound} gives
\[
 \frac{\ell(z)}s\lesssim\frac{\ell(t)}s+s^{-\eta/(1+\eta)}
 \lesssim\left(\frac{\rho}{s}\right)^2.
\]
Thus $\ell(z)/r\lesssim\rho/s$ for $r\geq\rho$, and
\eqref{g:rho-conditions} holds for $A$ sufficiently large.
Substituting \eqref{g:coefficient-rate} in \eqref{g:mean-error} gives
\[
 \frac{s^2|F_t(s)|}{M_t(s)}
 \lesssim (\rho/s)^\eta+(\rho/s)^{\beta-\eta}
 \lesssim (\ell(t)/s)^{\eta^2/4}.
\]
This proves \textup{(ii)} with $\delta=\eta^2/4$.

\smallskip
\noindent\underline{Proof of (iii).}
We apply \eqref{g:mean-transfer} again, now with $\rho$ given by
\eqref{g:rho-choice}. By \textup{(ii)}, for any $s_1\geq s_2$ in the
range of the proposition,
\[
 \int_{s_2}^{s_1}\frac{\tau^2|F_t(\tau)|}{M_t(\tau)}\frac{\dd\tau}{\tau}
 \lesssim\int_{s_2}^\infty\left(\frac{\ell(t)}{\tau}\right)^\delta
 \frac{\dd\tau}{\tau}
 =\frac1\delta\left(\frac{\ell(t)}{s_2}\right)^\delta.
\]
Hence $M_t(s_1)\lesssim M_t(s_2)$.

\smallskip
\noindent\underline{Proof of (iv).}
Taking $t=0$ in \textup{(iii)}, we see that $M_0$ is bounded.
Hence $\int_A^\infty\tau|F_0(\tau)|\dd\tau<\infty$ by \textup{(ii)}.
Letting $s_1\to\infty$ in \eqref{g:integrated-mean}, we obtain
\[
 a:=\lim_{s_1\to\infty}M_0(s_1)
 =M_0(s_2)+\frac{s_2M_0'(s_2)}{\beta+1}
 +\frac1{\beta+1}\int_{s_2}^\infty\tau F_0(\tau)\dd\tau\geq0.
\]

It remains to show that $a>0$. Suppose that $a=0$.
Then by \textup{(ii)} and \textup{(iii)},
\[
 |s_2M_0'(s_2)+(\beta+1)M_0(s_2)|
 \lesssim\int_{s_2}^\infty\tau^{-1-\delta}M_0(\tau)\dd\tau
 \lesssim s_2^{-\delta}M_0(s_2).
\]
Dividing by $s_2M_0(s_2)$, we have
$|(\log(s_2^{\beta+1}M_0(s_2)))'|\lesssim s_2^{-1-\delta}$.
Thus, by \textup{(i)},
\[
 W(s_2,0)\sim M_0(s_2)\sim s_2^{-1-\beta}.
\]

We now apply \eqref{g:point-comparison} at $X_t$. Since $\ell(t)=o(t)$,
we have $s_1=t$ for $t>0$ sufficiently large. By \eqref{g:marked-radii}
and \eqref{g:vertical},
\[
 0<\ell'(t)\sim\vec\nu_z(X_t)
 \lesssim\ell(t)^{-\mu-\eta}t^\eta W(t,0)
 \lesssim t^{-1-\beta+\eta}.
\]
Since $\eta<\beta$, integrating in $t$ gives $\sup_{t>0}\ell(t)<\infty$,
contradicting \eqref{g:marked-radii}. Hence $a>0$.
\end{proof}

\begin{remark}
We follow Simon's cylindrical argument~\cite{Simon89}. The difference
lies in the estimate of the integral in \eqref{g:mean-transfer}.
Using only $s^2|F_t(s)|/M_t(s)\leq(\beta+1)\eta$ gives a factor
$(s_1/s_2)^\eta$. In our case the $O(k+1)\times O(l+1)$ symmetry
and \eqref{g:outer-v-bound} give the radial equation \eqref{g:radial}
for $h$ at each fixed height. Its left-hand side is the linearization
of the equation for the minimizing leaves at $C$. This gives
\eqref{g:coefficient-rate} and hence the power decay in
Proposition~\ref{g:mean-prop}\textup{(ii)}. The integral in
\eqref{g:mean-transfer} is then uniformly bounded, giving
\textup{(iii)} without the $\varepsilon$-loss.
\end{remark}

\begin{figure}[!ht]
\centering
\begin{tikzpicture}[x=1.04cm,y=1.04cm,>=Stealth,font=\small,
                    line cap=round,line join=round]
 \def\meanarc#1#2{%
   \pgfmathsetmacro{\angA}{acos((#2)/(#1))}
   \pgfmathsetmacro{\angB}{acos(2*(#2)/(#1))}
   \draw[gray,densely dashed] (0,#1) arc (90:\angA:#1);
   \draw[gray,densely dashed] (0,-#1) arc (-90:-\angA:#1);
   \draw[orange!80!black,very thick] (\angA:#1) arc (\angA:\angB:#1);
   \draw[orange!80!black,very thick] (-\angA:#1) arc (-\angA:-\angB:#1);
   \draw[leafgreen,very thick] (\angB:#1) arc (\angB:-\angB:#1);
 }
 \begin{scope}
   \fill[gray!10] (0,-1.95) rectangle (.37,1.95);
   \fill[orange!9] (.37,-1.95) rectangle (.74,1.95);
   \draw[->] (0,-2.18)--(0,2.36) node[above] {$z$};
   \draw[->] (-.16,0)--(4.04,0) node[right] {$r$};
   \draw[gray,densely dotted] (.37,-1.95)--(.37,1.95);
   \draw[orange!70!black,densely dotted] (.74,-1.95)--(.74,1.95);
   \meanarc{1.95}{.37}
   \draw[thin] (0,0)--(36:1.95) node[pos=.72,below right=-1pt] {$s$};
   \draw[thin,->] (0,.65) arc (90:36:.65);
   \node[fill=white,inner sep=.8pt] at (63:.43) {$\theta$};
   \fill (0,0) circle (1.15pt) node[left=2pt] {$(0,t)$};
   \fill[leafgreen] (1.95,0) circle (1.55pt)
       node[below right=1pt,black] {$(s,t)$};
   \draw[gray,thin] (.37,1.915)--(1.11,2.23)--(1.49,2.23)
       node[right,black] {$r=\rho_t(s)$};
   \draw[orange!75!black,thin] (.74,-1.804)--(1.24,-2.11)--(1.49,-2.11)
       node[right,black] {$r=2\rho_t(s)$};
   \node[leafgreen] at (2.38,1.04) {$\Gamma_{s,t}$};
   \node at (1.54,-2.68) {(a) The mean $M_t(s)$};
 \end{scope}
 \begin{scope}[xshift=7.05cm,yshift=-1.94cm]
   \draw[->] (0,-.22)--(0,4.37) node[above] {$z$};
   \draw[->] (-.15,0)--(4.16,0) node[right] {$r$};
   \draw[leafblue!85,densely dashed] (0,0)--(2.14,4.28)
        node[right] {$z=2r$};
   \draw[gray,thin] (0,2.8)--(3.18,2.8);
   \node[below left] at (0,0) {$0$};
   \node[left] at (0,2.8) {$t$};
   \begin{scope}[yshift=2.912cm]
     \meanarc{.55}{.116}
     \meanarc{.96}{.194}
     \meanarc{1.40}{.269}
     \foreach \rad in {.55,.96,1.40}
       \fill[leafgreen] (\rad,0) circle (1.45pt);
     \draw[->,leafblue,thick] (.57,.13)--(1.34,.13);
     \draw[thin,->,shorten >=2pt] (-.14,-.65) node[left] {$(s,t)$}
             --(.55,0);
     \draw[thin,->,shorten >=2pt] (2.28,.37) node[right] {$(t/2,t)$}
             --(1.40,0);
   \end{scope}
   \draw[leafblue,thick,->] (1.40,2.72)--(1.40,.09);
   \node[right,leafblue] at (1.45,1.01) {Harnack};
   \fill[leafblue] (1.4,0) circle (1.45pt)
          node[below right,black] {$(t/2,0)$};
   \node at (1.72,-.815) {(b) Comparison for $A\ell(t)\leq s<t/2$};
 \end{scope}
\end{tikzpicture}
\caption{}
\label{fig:sectors}
\end{figure}

\begin{proof}[Proof of Theorem~\ref{thm:growth}]
By Proposition~\ref{g:mean-prop}\textup{(i), (iv)},
\begin{equation}\label{g:zero-level}
 W(s,0)\sim M_0(s)\sim1\quad\text{for }s\geq A.
\end{equation}
Let $|X|\geq1$ and $t=u(X)$. Near the tip of $\{u=t\}$ we may
not have a normal graph representation. We first move along this
level to $P(s,t)$ with $s=2A|X|$. Then $s\geq A\ell(t)$ since
$\ell(t)\leq1+|X|$. As $|P(s,t)|\sim|X|$, \eqref{g:level-harnack}
and \eqref{g:W-normal} give
\[
 |X|^\mu\vec\nu_z(X)\sim s^\mu\vec\nu_z(P(s,t))\sim W(s,t).
\]
For the upper bound it therefore suffices to show that
\begin{equation}\label{g:W-lower}
 W(s,t)\gtrsim1\quad\text{for }s\geq A\ell(t).
\end{equation}
If $|t|\leq2s$, this follows from \eqref{g:vertical} and \eqref{g:zero-level}.
If $|t|>2s$, we move farther out on $\{u=t\}$ to radius $|t|/2$.
At this radius we can compare heights $t$ and $0$ by Harnack's inequality
(see Figure~\ref{fig:sectors}(b)). By
Proposition~\ref{g:mean-prop}\textup{(i), (iii)} and \eqref{g:vertical},
\[
 W(s,t)\sim M_t(s)\gtrsim M_t(|t|/2)\sim W(|t|/2,t)
 \sim W(|t|/2,0)\sim1.
\]
Thus $|\nabla u(X)|\leq1/\vec\nu_z(X)\lesssim |X|^\mu$.

For the lower bound, take $s=R/2$. Then $P(s,0)\in B_R$ by
\eqref{g:W-normal}. By \eqref{g:gradient-identity} and \eqref{g:zero-level},
\[
 \sup_{B_R}|\nabla u|\geq|\nabla u(P(s,0))|
 \geq\frac{s^\mu}{W(s,0)}\gtrsim R^\mu.\qedhere
\]
\end{proof}

\begingroup
\renewcommand{\addcontentsline}[3]{}

\section*{Acknowledgements}
Juncheng Wei was supported by the National R\&D Program of China
(Grant No.~2022YFA1005602) and the Hong Kong General Research Fund
(Grant No.~14303125, ``On Fujita equation in the critical or
supercritical regime''). The second author thanks Yang Yang for helpful discussions on related problems. She also thanks Yuanze Wu for pointing out the recent work of
Yipeng Wang~\cite{WangBDGG}.

\section*{Declaration of AI assistance}

This project began with our study of the BDGG graph and the series
of papers by Mooney and Yang, during which we had many discussions
with ChatGPT (OpenAI). In this work, we used AI to trace the history
of the problem, explore possible approaches and discuss technical
details of the proofs. We also used AI in preparing the figures and
the manuscript. The authors take full responsibility for all
mathematical results and proofs.

\endgroup

\end{document}